\documentclass[12pt,a4paper]{article}
\usepackage[T1]{fontenc}
\usepackage[english]{babel}
\usepackage{lmodern}
\usepackage{amssymb,amsmath,amsthm,mathtools}
\usepackage[hmargin=2.5cm,vmargin=2cm]{geometry}
\usepackage{microtype}
\usepackage{authblk}
\usepackage{cite}
\usepackage{tikz}
\usepackage{enumitem}
\usepackage[hidelinks]{hyperref}
\usepackage[capitalise,nameinlink,noabbrev]{cleveref}
\hypersetup{
  pdftitle={On the edge density of cycle-critical signed graphs},
  pdfauthor={Zhouningxin Wang},
  pdfsubject={Graph homomorphisms, signed graphs and extremal graph theory},
  pdfkeywords={Graph homomorphisms; cycle-critical graphs; edge density; signed graphs; planar graphs; negative girth}
}

\newtheorem{theorem}{Theorem}[section]

\newtheorem{lemma}[theorem]{Lemma}
\newtheorem*{claim}{Claim}
\newtheorem{observation}[theorem]{Observation}
\Crefname{observation}{Observation}{Observations}
\newtheorem{corollary}[theorem]{Corollary}
\newtheorem{question}[theorem]{Question}
\Crefname{question}{Question}{Questions}
\theoremstyle{definition}
\newtheorem{definition}[theorem]{Definition}
\Crefname{definition}{Definition}{Definitions}
\newtheorem{problem}[theorem]{Problem}
\Crefname{problem}{Problem}{Problems}
\numberwithin{equation}{section}
\numberwithin{figure}{section}

\definecolor{markededge}{RGB}{0,84,108}
\definecolor{inputpath}{RGB}{153,65,24}
\newcommand{\Z}{\mathbb Z}
\newcommand{\R}{\mathbb R}
\newcommand{\Ecal}{\mathcal E}
\newcommand{\symbolbold}[1]{\boldsymbol{#1}}
\newcommand{\T}{\mathsf T}
\DeclareMathOperator{\rk}{rank}
\DeclareMathOperator{\diag}{diag}
\allowdisplaybreaks[1]

\begin{document}

\title{On the edge density of cycle-critical signed graphs}
\author{Zhouningxin Wang}
\affil{\small School of Mathematical Sciences and LPMC, Nankai University,
Tianjin 300071, China.\protect\newline
\href{mailto:wangzhou@nankai.edu.cn}{wangzhou@nankai.edu.cn}}
\date{}
\maketitle

\begin{abstract}
Let $\ell$ be an integer with $\ell\geq 3$ and let $H$ be
a positive odd cycle or a negative even cycle of length $\ell$.
We prove that every \(H\)-critical signed graph \(G\) satisfies \(e(G)\geq\max\left\{\frac{\ell}{\ell-1}v(G)-\frac{\ell-3}{\ell-1},\,
\frac{3\ell-3}{3\ell-5}v(G)\right\}\), and characterize the signed graphs attaining equality in either bound. Moreover, 
for \(\ell\ge4\), if \(G\) is not a signed subdivision of \(K_4\), then
\(e(G)\geq\frac{4\ell-4}{4\ell-7}v(G)\). This bound is sharp.

For composite \(\ell\), the coefficient \(\frac{\ell}{\ell-1}\) is
asymptotically sharp even for planar graphs. For odd composite \(\ell\), our examples answer a question of Postle and Smith-Roberge
[Combinatorica, (42) 2022]
in the negative. For prime \(\ell=2k+1\ge5\), the asymptotic minimum density of \(C_{2k+1}\)-critical series-parallel graphs is \(\frac{\ell-1}{\ell-2}\).

As planar applications, we show that every signed bipartite planar graph of negative girth at least \(4k\)
admits a homomorphism to \(C_{-2k}\) for every \(k\ge2\), and construct arbitrarily large planar \(C_{-2k}\)-critical graphs of negative girth \(4k-2\), proving the tightness.

\end{abstract}

\linespread{0.96}\selectfont
\setlength{\topsep}{7pt plus 2pt minus 2pt}
\setlength{\partopsep}{1pt plus 1pt minus 1pt}
\setlength{\abovedisplayskip}{7pt plus 2pt minus 3pt}
\setlength{\belowdisplayskip}{7pt plus 2pt minus 3pt}
\setlength{\belowdisplayshortskip}{5pt plus 2pt minus 2pt}
\setlength{\intextsep}{9pt plus 2pt minus 2pt}
\setlength{\textfloatsep}{12pt plus 2pt minus 3pt}

\section{Introduction}\label{introduction}

How few edges can an \(H\)-critical graph have for a given number of
vertices? For \(H=K_{r-1}\), Kostochka and Yancey~\cite{KYgeneral}
determined the asymptotic minimum edge density of \(r\)-critical graphs for every \(r\ge4\). For any positive odd cycles and negative even cycles \(H\), we aim to determine the minimum edge density of \(H\)-critical
signed graphs and characterize all graphs attaining it.

For any graph \(G\), let \(v(G)\) and \(e(G)\) denote its numbers of
vertices and edges, respectively. Its \emph{edge density} is
\(\frac{e(G)}{v(G)}\). A \emph{signed graph} has a signature
\(\sigma:E(G)\to\{+,-\}\). A cycle is \emph{positive} (or \emph{negative})
if the number of negative edges is even (or odd, respectively).
We view ordinary graphs as signed graphs
with all edges positive. \emph{Switching} at \(X\subseteq V(G)\)
reverses the signs of the edges with exactly one end in \(X\).

A \emph{homomorphism} of a signed graph \(G\) to a signed graph \(H\),
or an \emph{\(H\)-coloring}, is an adjacency-preserving vertex mapping
that preserves edge signs after switching \(G\).
For all-positive graphs, this is the usual graph homomorphism.
We write \(G\to H\) if \(G\) admits a homomorphism to \(H\).

The sign of a walk is the product of its edge signs, with multiplicity.
Switching preserves the sign of a closed walk, which crosses each cut an even number of times. For \(i,j\in\{0,1\}\), let \(g_{ij}(G)\) be the length of a shortest closed walk of sign \((-1)^i\) whose length is congruent to \(j\) modulo two, or \(\infty\) if none exists. Homomorphisms preserve the lengths and signs of closed walks, so \(G\to H\) implies \(g_{ij}(G)\ge g_{ij}(H)\) for all \(i,j\).

\begin{definition}[Naserasr, Pham and Wang~{\cite{NPW}}]\label{criticality}
For any graph \(H\), a graph \(G\) is \emph{\(H\)-critical} if
\(g_{ij}(G)\ge g_{ij}(H)\) for all \(i,j\in\{0,1\}\) and
\(G\) admits no homomorphism to \(H\) but any proper subgraph of \(G\) does.
\end{definition}

The \emph{girth} \(g(G)\), \emph{odd girth} \(g_o(G)\) and
\emph{negative girth} \(g_-(G)\) are the lengths of a shortest cycle,
odd cycle and negative cycle, respectively, or \(\infty\) if none
exists. A shortest odd or negative closed walk is a cycle, since
splitting it at a repeated vertex preserves the property in one part.

For a positive odd cycle \(C_{2k+1}\), we recover the ordinary
graph problem. Indeed, \Cref{criticality} requires \(g_o(G)\ge2k+1\)
and excludes negative closed walks. Switch \(G\) so that every edge
of a spanning forest is positive. Each remaining edge is positive
because its fundamental cycle is positive. The same holds for the
target. We therefore use all-positive representatives in this case.
The odd girth condition excludes the shorter odd cycles counted as
critical in~\cite{DP,PSR}.

For a negative even cycle \(C_{-2k}\) with \(k\ge2\), the girth conditions
in \Cref{criticality} exclude odd closed walks of either sign and
negative closed walks of length less than \(2k\). Equivalently,
\(G\) is bipartite and \(g_-(G)\ge2k\). We take one edge of
\(C_{-2k}\) to be negative and all others positive.

\subsection{Edge density of critical graphs and tightness}\label{edge-density}

Dirac initiated the study of the minimum number of edges in a
color-critical graph with a given number of vertices. For \(C_3\),
Kostochka and Yancey settled the conjectures of Gallai and
Ore~\cite{KY}. The following theorem summarizes known edge density
bounds for cycle-critical signed graphs.

\begin{theorem}\label{known-density}
\leavevmode
\begin{itemize}\setlength{\itemsep}{1pt}
  \raggedright
  \item \textup{(Dirac~\cite{Dirac})}
  Every \(C_3\)-critical graph \(G\) other than \(K_4\) satisfies
  \(e(G)\ge\frac{3}{2}v(G)+\frac{1}{2}\).
  \item \textup{(Kostochka and Yancey~\cite{KY,KYore})}
  Every \(C_3\)-critical graph \(G\) satisfies
  \(e(G)\ge\frac{5}{3}v(G)-\frac{2}{3}\), with equality if and only if
  \(G\) is a \(4\)-Ore graph.
  \item \textup{(Naserasr, Pham and Wang~\cite{NPW})}
  Every \(C_{-4}\)-critical signed graph \(G\) satisfies
  \mbox{\(e(G)\geq\frac{4}{3}v(G)\)}, with one exception up to switching
  and isomorphism, on seven vertices and nine edges.
  \item \textup{(Dvo\v{r}\'ak and Postle~\cite{DP})}
  Every \(C_5\)-critical graph \(G\) satisfies
  \mbox{\(e(G)\geq\frac{5}{4}v(G)-\frac{1}{2}\)}.
  Equality holds for exactly two graphs, both on ten vertices.
  \item \textup{(Postle and Smith-Roberge~\cite{PSR})}
  Every \(C_7\)-critical graph \(G\) satisfies
  \mbox{\(e(G)\geq\frac{17}{15}v(G)-\frac{2}{15}\)}.
  \item \textup{(Borodin, Kim, Kostochka and West~\cite{BKKW})}
  Let $k$ be an integer with $k\geq 2$.
  Every \(C_{2k+1}\)-critical graph \(G\) of girth at least
  \(6k-2\) satisfies \mbox{\(e(G)\geq\frac{10k-1}{10k-4}v(G)\)}.
  \item \textup{(Postle and Smith-Roberge~\cite{PSR})}
  Let $k$ be an integer with $k\geq 2$.
  Every \(C_{2k+1}\)-critical graph \(G\) satisfies
  \mbox{\(e(G)\geq\frac{4k+1}{4k}v(G)+\frac{1}{3k}\)}.
\end{itemize}
\end{theorem}

For positive odd cycles and negative even cycles, the critical graphs of minimum
density are the following subdivisions of \(K_4\).

\begin{definition}[The family \(\Ecal_{\ell}\)]\label{extremal-family}
In a plane \(K_4\) with vertices \(x_1,x_2,x_3,x_4\), assign weight
\(t_i\in\Z_{\ge0}\) to the face \(i\) opposite \(x_i\).
Let \(K_4(t_1,t_2,t_3,t_4)\) be the subdivision in which the edge
shared by faces \(i,j\) becomes a path of length \(1+t_i+t_j\).

Let $\ell$ be an integer with $\ell\geq 3$. Define
\begin{equation}\label{eq:first-family}
 \Ecal_\ell=\bigl\{K_4(t_1,t_2,t_3,t_4):
      t_i\in\Z_{\ge0},\ t_1+t_2+t_3+t_4=\ell-3\bigr\}.
\end{equation}
Give each replacement path the sign of the target cycle: for odd
\(\ell\) use only positive edges, and for even \(\ell\) make exactly
one edge of each path negative. Include all switching-equivalent signatures.
\end{definition}

\begin{figure}[!ht]
\centering
\begin{tikzpicture}[font=\small, line width=.6pt,
  branch/.style={circle,fill=black,inner sep=1.75pt},
  internal/.style={circle,draw,fill=white,inner sep=1.35pt},
  negative/.style={inputpath,dash pattern=on 2.5pt off 1.6pt,line width=.9pt},
  focus/.style={markededge,line width=1.25pt}]
  \foreach \panel/\shift in {0/0,1/7.45}{
    \begin{scope}[xshift=\shift cm]
      \coordinate (x1) at (-2.56,0);
      \coordinate (x2) at (2.56,0);
      \coordinate (x3) at (0,3.38);
      \coordinate (x4) at (0,1.19);
      \ifnum\panel=0
        \draw (x3)--(x1)--(x2)--cycle (x1)--(x4)--(x2);
        \draw[focus] (x3)--(x4);
        \node[markededge] at ( .71,1.42) {\(t_1=2\)};
        \node[markededge] at (-.71,1.42) {\(t_2=1\)};
        \node at (0,.37) {\(t_3=0\)};
        \node at (1.75,2.89) {\(t_4=0\)};
      \else
        \path (x1)--coordinate[midway] (a) (x3);
        \path (x1)--coordinate[midway] (b) (x4);
        \path (x2)--coordinate[pos=.33333] (c) coordinate[pos=.66667] (d) (x3);
        \path (x2)--coordinate[pos=.33333] (e) coordinate[pos=.66667] (f) (x4);
        \path (x3)--coordinate[pos=.25] (g) coordinate[midway] (h)
                   coordinate[pos=.75] (i) (x4);
        \draw (a)--(x3)--(d) (b)--(x4)--(f);
        \draw (c)--(d) (e)--(f);
        \draw[focus] (x3)--(i);
        \draw[negative] (x1)--(x2) (x1)--(a) (x1)--(b)
                        (x2)--(c) (x2)--(e) (i)--(x4);
        \foreach \pt in {a,b,c,d,e,f,g,h,i}
          \node[internal] at (\pt) {};
        \node[markededge] at (.30,2.02) {\(\mathbf{4}\)};
        \node at (-1.15,1.00) {\(2\)};
        \node at ( 1.15,1.00) {\(3\)};
        \node at (-1.52,1.89) {\(2\)};
        \node at ( 1.52,1.89) {\(3\)};
        \node at (0,.30) {\(1\)};
      \fi
      \foreach \idx/\side in {1/left,2/right,3/above,4/below}
        \node[branch,label={\side:\(x_{\idx}\)}] at (x\idx) {};
    \end{scope}
  }
\end{tikzpicture}
\caption{The construction of \(K_4(2,1,0,0)\in\Ecal_6\).
The edge \(x_3x_4\) separates faces \(1\) and \(2\), so its replacement
path has length \(1+2+1=4\).
Open circles mark new vertices and dashed edges are negative.}
\label{face-subdivision}
\end{figure}
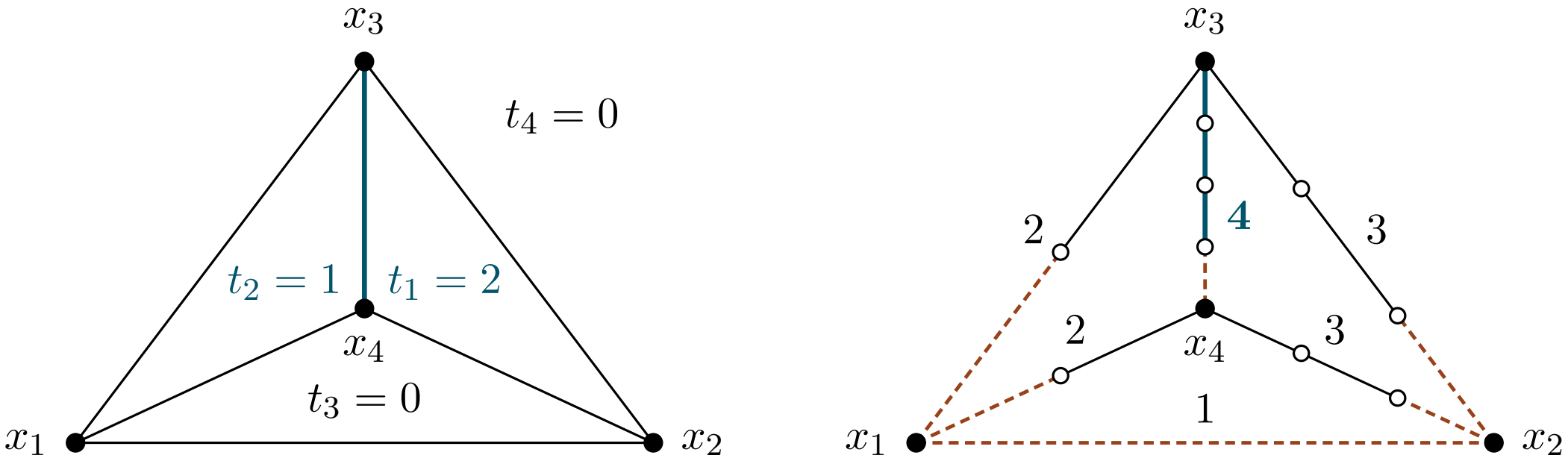

Summing the path lengths around face \(i\) gives
\(3+2t_i+\sum_jt_j=\ell+2t_i\) (\Cref{face-subdivision}).
Every nonfacial cycle is a subdivided quadrilateral of length \(2\ell-2\).
For even \(\ell\), only the facial cycles are negative.
Thus the girth condition holds in both cases.

\begin{samepage}
\begin{theorem}\label{minimum-density}
Let $\ell$ be a positive integer with $\ell\geq 3$. Let $H$ be a positive
odd cycle or a negative even cycle of length $\ell$.
Every \(H\)-critical signed graph \(G\) satisfies
\begin{equation}\label{eq:main}
  e(G)\geq\max\left\{
    \frac{\ell}{\ell-1}v(G)-\frac{\ell-3}{\ell-1},\,
    \frac{3\ell-3}{3\ell-5}v(G)
  \right\}.
\end{equation}
Equality in either bound holds if and only if \(G\in\Ecal_{\ell}\).
\end{theorem}
\end{samepage}

For \(C_3\), both bounds reduce to \(e(G)\ge\frac{3}{2}v(G)\),
with equality only for \(K_4\) up to switching.
The Kostochka--Yancey bound is stronger for \(v(G)>4\).

For \(C_{2k+1}\) with \(k\ge2\), \Cref{minimum-density} raises the density
bound of Borodin, Kim, Kostochka and West from \(\frac{10k-1}{10k-4}\) to
\(\frac{3k}{3k-1}\) and removes the assumption \(g(G)\ge6k-2\).
Every graph attaining the minimum has \(6k-2\) vertices, whereas the smallest
\(C_{2k+1}\)-critical graph has \(4k\) vertices by a result of Beaudou,
Foucaud and Naserasr~\cite{BFN}. The first bound in
\Cref{minimum-density} increases the coefficient of \(v(G)\) in the
general bound of Postle and Smith-Roberge from \(1+\frac{1}{4k}\)
to \(1+\frac{1}{2k}\).

For \(C_5\), we recover the Dvo\v{r}\'ak--Postle bound and both
extremal graphs \(K_4(2,0,0,0)\) and \(K_4(1,1,0,0)\).
For \(C_7\), our result improves the bound of Postle and Smith-Roberge
stated in \Cref{known-density}.

For \(C_{-4}\), only \(K_4(1,0,0,0)\) attains \(3e(G)=4v(G)-1\)
up to switching and isomorphism. Integrality gives \(3e(G)\ge4v(G)\)
otherwise, recovering the Naserasr--Pham--Wang bound.
For \(C_{-6}\), the three partitions of \(3\) give the three graphs
attaining equality in \(e(G)\geq\frac{15}{13}v(G)\) up to switching
and isomorphism.

\begin{theorem}\label{outside-k4}
Let $\ell$ be an integer with $\ell\geq 4$. Let \(H\) be a positive odd
cycle or a negative even cycle of length \(\ell\), and let \(G\) be
an \(H\)-critical signed graph.
If the underlying graph of \(G\) is not a subdivision of \(K_4\), then
\[
                  e(G)\geq\frac{4\ell-4}{4\ell-7}v(G).
\]
For every such \(H\), equality holds for a planar \(H\)-critical signed graph
with \(4\ell-7\) vertices and \(4\ell-4\) edges.
\end{theorem}

Among \(C_3\)-critical graphs that are not subdivisions of \(K_4\),
the minimum edge density is \(\frac{11}{7}\), attained by the Moser spindle.

We adapt Jafari's lattice method for three-flow-critical graphs~\cite{Jafari}
to compare the potential of \(G\) with that of its proper subgraphs
(\Cref{local-rank}). If \(G\) attains either bound in
\Cref{minimum-density}, suppressing its vertices of degree two
leaves \(K_4\) (\Cref{skeleton}).
For planar \(G\), the first bound in \Cref{minimum-density} also follows
by applying Jafari's partition criterion~\cite[v3]{Jafari}
to the planar dual and using Euler's formula (see \Cref{folding}).

Can the coefficient \(\frac{\ell}{\ell-1}\) in \Cref{minimum-density}
be increased at the cost of a smaller constant term?
Dvo\v{r}\'ak and Postle~\cite{DP} conjectured that every \(C_5\)-critical
graph \(G\) satisfies \mbox{\(e(G)\geq\frac{14}{11}v(G)-\frac{9}{11}\)}.
Subdividing each edge of a \(6\)-Ore graph twice gives a \(C_5\)-critical
graph attaining equality.

\begin{problem}[Postle and Smith-Roberge~{\cite{PSR}}]\label{ore-problem}
Let $k$ be an integer with $k\geq 3$. Does every \(C_{2k+1}\)-critical graph
\(G\) satisfy
\begin{equation}\label{eq:ore}
   e(G)\geq\frac{k(2k+3)}{2k^2+2k-1}v(G)
       -\frac{(k+1)(2k-1)}{2k^2+2k-1}?
\end{equation}
\end{problem}

Postle and Smith-Roberge~\cite{PSR} showed that replacing each edge
of a \((2k+2)\)-Ore graph with a path of length \(2k-1\) gives a
\(C_{2k+1}\)-critical graph attaining equality in \eqref{eq:ore}
(see \Cref{odd-density}).

For a cycle, \eqref{eq:ore} reduces to \(v(G)\le2k-1\), so the
short odd cycles excluded by \Cref{criticality} satisfy it.

\begin{theorem}\label{asymptotic-density}
Let \(H\) be a positive odd cycle or a negative even cycle, and suppose
its length \(\ell\) is composite. Let $h$ be an odd integer with $h\geq 3$.
There exists an \(H\)-critical signed series-parallel graph \(G\) with
\(v(G)=(\ell-1)h\) and \(e(G)=\ell h\).
\end{theorem}

By the \emph{asymptotic minimum density} we mean the limit inferior
of \(\frac{e(G)}{v(G)}\) as \(v(G)\to\infty\) within the given class.
For composite \(\ell\), \Cref{minimum-density,asymptotic-density} give
\(\frac{\ell}{\ell-1}\) as the asymptotic minimum density of
\(H\)-critical signed graphs, even when restricted to planar graphs
or to series-parallel graphs.
For odd composite \(\ell=2k+1\), the graphs in \Cref{asymptotic-density}
violate \eqref{eq:ore} whenever \(h>(k+1)(2k-1)\), answering
\Cref{ore-problem} negatively.

For prime \(\ell\), we use the Cauchy--Davenport theorem to obtain
a stronger density bound for series-parallel graphs.

\begin{theorem}\label{prime-networks}
Let $k$ be an integer with $k\geq 2$. Suppose that \(\ell=2k+1\)
is prime. Every \(C_{2k+1}\)-critical
series-parallel graph \(G\) satisfies
\[
  e(G)\geq\frac{\ell-1}{\ell-2}v(G)-1.
\]
The equality can be attained by graphs with arbitrarily many vertices.
\end{theorem}

Thus the asymptotic minimum density in this class is
\(\frac{\ell-1}{\ell-2}\).
For unrestricted \(C_{2k+1}\)-critical graphs, \Cref{odd-density}
gives upper and lower bounds on the asymptotic minimum density.

\subsection{Homomorphisms of planar graphs of given girth}\label{planar-homomorphisms}

We use \Cref{minimum-density} to prove the homomorphism statements in
\Cref{planar-girth,planar-negative-girth}. Let \(\ell\) be the length
of the target cycle. A plane counterexample \(G\) with the fewest
vertices and, subject to this, the fewest edges is critical.
The folding lemmas of Klostermeyer and Zhang~\cite{KZ}
and Naserasr, Rollov\'a and Sopena~\cite{NRSfold} imply
that every face has length at least \(4k+3=2\ell+1\) for \(C_{2k+1}\)
and at least \(4k=2\ell\) for \(C_{-2k}\). Otherwise we could identify
two vertices on a face boundary and color the smaller graph.
Counting each edge twice on face boundaries and applying Euler's
formula gives \(e(G)\le\frac{\ell}{\ell-1}(v(G)-2)\). This contradicts
the first bound in \Cref{minimum-density}. Kostochka and Yancey~\cite{KY}
used a similar comparison for \(4\)-critical graphs.

\subsubsection{Positive odd cycles}

By duality, the planar case of Jaeger's circular flow
conjecture~\cite{Jaeger} asserts that every planar graph \(G\) with
\(g(G)\ge4k\) admits a homomorphism to \(C_{2k+1}\). Zhang~\cite{Zhang}
strengthened the conjecture by replacing this condition with
\(g_o(G)\ge4k+1\). Han, Li, Wu and Zhang~\cite{HLWZ} disproved the
general circular flow conjecture with nonplanar examples.
By planar duality, the results of
Lov\'asz, Thomassen, Wu and Zhang~\cite{LTWZ} and
Jafari~\cite{Jafari} give sufficient girth bounds of
\(6k\) and \(4k+2\), respectively.
Cranston and Li~\cite{CL} obtained \(10\) for \(C_5\) and \(16\) for \(C_7\).

Dvo\v{r}\'ak and Postle~\cite{DP} obtained the odd girth bound \(11\)
for \(C_5\), Postle and Smith-Roberge~\cite{PSR} obtained \(17\)
for \(C_7\), and Cranston, Li, Wang and Wei~\cite{CLWW} obtained \(23\)
for \(C_9\).
\Cref{minimum-density} gives another proof of the following
result of Naserasr~\cite{Nas}.

\begin{corollary}\label{planar-girth}
Let \(k\) be a positive integer.
Every ordinary planar graph \(G\) with \(g_o(G)\ge4k+3\) admits a homomorphism
to \(C_{2k+1}\). In particular, \(g(G)\ge4k+2\) suffices.
\end{corollary}

Planar \(C_{2k+1}\)-critical graphs of odd girth \(4k-1\) are known
(see, for example, the construction in~\cite{CLWW}).
Thus, for \(k\ge2\), only odd girth \(4k+1\) remains unsettled.

\subsubsection{Negative even cycles}

For signed bipartite planar graphs, Naserasr, Rollov\'a and
Sopena~\cite{NRS} proposed \(g_-(G)\ge4k-2\) to guarantee
\(G\to C_{-2k}\). For \(C_{-4}\), Naserasr, Pham and Wang~\cite{NPW}
proved that negative girth~\(8\) suffices but \(6\) does not. Charpentier, Naserasr
and Sopena~\cite{CNS} obtained the general bound \(8k-2\), which
Li, Naserasr, Wang and Zhu~\cite{LNWZ} improved to \(6k-2\).
Li, Shi, Wang and Wei~\cite{LSWW} obtained \(14\)
for \(C_{-6}\) and \(20\) for \(C_{-8}\), with counterexamples at
negative girth \(4k-4\).

For signed bipartite graphs, \(G\to C_{-2k}\) is equivalent to
\(\chi_c(G)\le\frac{4k}{2k-1}\)~\cite{NWcliques},
where \(\chi_c\) denotes the circular chromatic number~\cite{NWZ}.
Naserasr~\cite{Nas} proved strict
inequality for planar \(G\) with \(g_-(G)\ge4k\) and observed that
the supremum of \(\chi_c\) over this class is \(\frac{4k}{2k-1}\),
as conjectured by Wang~\cite{WangThesis}.
We give a density proof of sufficiency and determine the sharp
threshold asked for by Wang~\cite{WangThesis}
and Li, Shi, Wang and Wei~\cite{LSWW}.

\begin{theorem}\label{planar-negative-girth}
Let $k$ be an integer with $k\geq 2$.
Every signed bipartite planar graph \(G\) with \(g_-(G)\ge4k\)
admits a homomorphism to \(C_{-2k}\). Moreover, the negative girth
bound is best possible: there is a planar
\(C_{-2k}\)-critical signed bipartite graph \(B_k\) with
\(g_-(B_k)=4k-2\).
\end{theorem}

Thus the least even threshold is \(4k\). If the threshold may be
any integer, it is \(4k-1\), since negative cycles in bipartite
graphs have even length. The duals of our examples answer one
question of Li, Shi, Wang and Wei~\cite{LSWW} (see \Cref{strong-orientations}).

\section{Edge density of cycle-critical signed graphs}\label{main-proof}

We use fundamental cycle matrices, lattice approximation and the
potential method to prove \Cref{minimum-density}. We first determine
which precolorings of the ends of a path extend to the whole path.

\subsection{Path constraints and cycle matrices}\label{paths}

Let \(H\) be a positive odd cycle or a negative even cycle, and let
\(\ell\) be its length. For \(H=C_{2k+1}\), take \(G\) all-positive.
For \(H=C_{-2k}\), fix a bipartition of \(G\).

\subsubsection{A common labeling for signed cycles}

Write \(\Z_\ell\) for the integers modulo \(\ell\) and label the
vertices of \(H\) in cyclic order by \(0,\ldots,\ell-1\). For \(H=C_{2k+1}\),
put \(\eta(uv)=1\) on every edge of \(G\). For \(H=C_{-2k}\), put
\(\eta(uv)=1\) on negative edges and \(0\) on positive edges.
For a walk \(W\), let \(\eta(W)\) be the sum of these values modulo two,
counting repetitions. Thus \(\eta(W)\) records the parity of the
length of \(W\) in the first case and of its number of negative edges
in the second.

We represent each \(H\)-coloring by a label function
\(f:V(G)\to\Z_{2\ell}\). We call \(f(v)\) the label of \(v\) and
\(f(v)\) modulo \(\ell\) its color. The labels satisfy
\begin{equation}\label{eq:edge-labels}
 f(v)-f(u)\equiv\ell\eta(uv)\pm1\pmod{2\ell}
 \qquad(uv\in E(G)).
\end{equation}
For \(H=C_{2k+1}\), the length \(\ell\) is odd. Thus for each color
\(a\in\Z_\ell\), there is a unique even element of \(\Z_{2\ell}\)
congruent to \(a\) modulo \(\ell\). Indeed, for
\(0\le a<\ell\), exactly one of \(a\) and \(a+\ell\) is even.
Use this even number as the vertex label. Adjacent colors differ by
\(\pm1\) modulo \(\ell\), so their even labels differ by
\(\ell\pm1\) modulo \(2\ell\). Conversely, reducing
\eqref{eq:edge-labels} modulo \(\ell\) gives a coloring.

For \(H=C_{-2k}\), let the edge joining \(\ell-1\) to \(0\) be negative.
Choose a switching of \(G\) that makes a given \(H\)-coloring
sign-preserving. Add \(\ell\) to the color of each switched vertex.
Before this addition, the
differences on positive and negative target edges are \(\pm1\) and
\(\ell\pm1\) modulo \(2\ell\), respectively. Adding \(\ell\) at one end
interchanges these sets, giving \eqref{eq:edge-labels}
for the original signature of \(G\). Conversely, switch the vertices
with labels in \(\{\ell,\ldots,2\ell-1\}\) and reduce the labels modulo
\(\ell\). This gives a sign-preserving homomorphism. Since adjacent
labels have opposite parity, we can translate the labels in each
component so that they are even on the first part and odd on the second.

\subsubsection{Extending a precoloring of the ends of a path}\label{path-extension}

Let \(P\) be a path of length \(a\) with ends \(u\) and \(v\).
Suppose that \(u\) and \(v\) have been assigned labels of the prescribed
parities. For \(C_{-2k}\), these labels specify both the colors and
whether the ends are switched. The precoloring extends to the internal
vertices of \(P\) if and only if
\begin{equation}\label{eq:string}
 f(v)-f(u)\in\ell\eta(P)+\{-a,-a+2,\ldots,a\}\pmod{2\ell}.
\end{equation}
Indeed, starting at \(u\), each choice of signs in \eqref{eq:edge-labels}
determines the successive labels. Choosing \(j\) plus signs and \(a-j\)
minus signs gives \(f(v)-f(u)\equiv\ell\eta(P)+2j-a\pmod{2\ell}\).
Every \(j\) from \(0\) to \(a\) is possible.

For \(C_{2k+1}\), a walk of length \(a\) must join the prescribed colors.
For either target, deleting an edge of \(P\) lets us color the two
remaining segments independently from their respective ends.

A cycle satisfying the girth conditions in \Cref{criticality} admits
a homomorphism to \(H\). For a positive even cycle, alternate between
the ends of one edge. Otherwise, go once around \(H\) and insert
backtracks to obtain the required length. The closed walk has the
sign of the cycle, so switching makes the edge signs agree.

We will often verify criticality by deleting one edge at a time.
Suppose \(G\) is not a cycle and has no isolated vertices.
If \(G\) admits no homomorphism to \(H\) but each \(G-e\) does, then
every proper subgraph is colorable, since it omits an edge.
The girth conditions also hold: a violation would give an uncolorable
cycle, necessarily a proper subgraph. Thus \(G\) is \(H\)-critical.

\subsubsection{Threads and the skeleton}

Now let \(G\) be an \(H\)-critical signed graph. Criticality implies
that \(G\) is connected and has minimum degree at least two. At a cut
vertex we could translate the labels on each side by an even constant
to make them agree. Thus \(G\) is \(2\)-connected.

A vertex of $G$ of degree at least $3$ is called a \emph{branch vertex}.
An \emph{\(a\)-thread} is a path of length \(a\) whose internal vertices
have degree two. The \emph{skeleton} \(S_G\) is an ordinary graph obtained
from \(G\) by replacing each maximal thread by a single edge.
Parallel edges are allowed. For each \(e\in E(S_G)\),
let \(P_e\) denote the corresponding thread and \(|P_e|\) its number
of edges. Write \(L(F)=\sum_{e\in F}|P_e|\) for \(F\subseteq E(S_G)\).

\begin{observation}\label{thread-properties}
For every \(H\)-critical signed graph \(G\), the following hold.
\begin{itemize}[nosep]
\item \(S_G\) is loopless, bridgeless, \(2\)-connected, and has minimum
degree at least three.
\item \(|P_e|\le\ell-2\) for every \(e\in E(S_G)\).
\item If \(e,e'\) are distinct parallel edges of \(S_G\), then
\(\eta(P_e)\ne\eta(P_{e'})\). In particular, \(S_G\) has edge
multiplicity at most two and \(v(S_G)\ge3\).
\item \(L(E(S_G))=e(G)\) and
\(e(G)-v(G)=e(S_G)-v(S_G)\ge\frac{1}{2}v(S_G)\).
In particular, \(e(G)\ge v(G)+2\).
\end{itemize}
\end{observation}

\begin{proof}
Extend an edge of \(G\) in both directions through vertices of degree
two. Since \(G\) is connected and is not a cycle, we reach a branch
vertex in each direction. These vertices are distinct: otherwise their
common vertex would separate the resulting cycle from the rest of
\(G\). Thus each edge lies in a unique maximal thread, and \(S_G\)
has no loops. Each branch vertex retains its degree. A bridge or cut
vertex of \(S_G\) would give a bridge or cut vertex of \(G\).

Note that \(|P_e|\le\ell-2\). Indeed, if \(|P_e|\ge\ell-1\) for
\(e=uv\), delete an edge of \(P_e\) and let \(f\) be an \(H\)-coloring
of the remaining graph. For fixed \(f(u)\), the first \(\ell\) choices
in \eqref{eq:string} give all \(\ell\) labels of the required parity
at \(v\), since consecutive choices differ by two modulo \(2\ell\).
Thus \(f(u),f(v)\) extend over \(P_e\), a contradiction.

Suppose two distinct maximal threads \(P,Q\) join \(u\) and \(v\)
with \(\eta(P)=\eta(Q)\) and lengths \(a\le b\), respectively.
Their lengths have the same parity, by the definition of \(\eta\)
for odd \(\ell\) and by bipartiteness for even \(\ell\).
Delete an edge of \(Q\) and color the remaining graph. To restore
\(Q\), follow the image of \(P\) and insert \(\frac{b-a}{2}\)
backtracks. Since \(P,Q\) have the same sign, this preserves the
switches at both ends and gives an \(H\)-coloring of \(G\), a
contradiction. Since \(\eta\) takes only
two values, the edge multiplicity is at most two. The minimum degree
condition now implies \(v(S_G)\ge3\). Since \(S_G\) is connected
and has no cut vertex, it is \(2\)-connected.

The maximal threads partition \(E(G)\), so \(L(E(S_G))=e(G)\).
Suppressing each vertex of degree two removes one edge and one vertex,
preserving \(e(G)-v(G)\). The inequalities follow from
\(2e(S_G)\ge3v(S_G)\), \(v(S_G)\ge3\) and integrality.
\end{proof}

Since \(G\) is connected, its cycle rank is \(e(G)-v(G)+1\).
The first bound in \Cref{minimum-density} is therefore equivalent to
\mbox{\(L(E(S_G))\le\ell(e(G)-v(G)+1)-3\)}.

\subsubsection{Contraction and residual constraints}\label{residual-constraints}

In auxiliary multigraphs, a cycle may be a loop or a pair of parallel
edges. In a connected multigraph \(J\), choose a direction for each
edge and fix a spanning tree. Each nontree edge determines a unique fundamental
cycle. Orient each such cycle independently.

The \emph{fundamental cycle matrix} \(B\) is defined as follows:
its rows are indexed by the fundamental cycles and its columns by
the edges of \(J\). For \(e\in E(C)\), the entry \(B_{C,e}\) is \(1\)
if the direction of \(e\) agrees with the orientation of \(C\) and
\(-1\) otherwise. For \(e\notin E(C)\), it is \(0\).
The nontree columns form a signed identity matrix.

A real \emph{circulation} assigns a real number to each edge so that,
at every vertex, the sum on incoming edges equals the sum on outgoing
edges. The rows of \(B\) form a basis
of the circulation space. Indeed, subtracting multiples of these rows
can make all nontree entries zero. The remaining circulation is zero
since a tree supports no nonzero circulation.

A vector \(\symbolbold{q}\in\R^{E(J)}\) satisfies \(B\symbolbold{q}=0\)
if and only if we can assign a real number \(x_v\) to each vertex \(v\)
of \(J\) so that \(q_e=x_v-x_u\) for every edge \(e\) directed from
\(u\) to \(v\). Indeed, these differences sum to zero around each cycle.
Conversely, if \(B\symbolbold{q}=0\), set \(x_v=0\) at a root of the
spanning tree and determine the other values along the tree edges.
The equation for each fundamental cycle then gives \(q_e=x_v-x_u\)
on its unique nontree edge \(e=uv\).

For \(F\subseteq E(J)\), let \(B_F\) be the submatrix of \(B\)
consisting of the columns indexed by the edges in \(F\).
Its rank is the dimension of the space of restrictions of circulations
to \(F\). Those vanishing on \(F\) are precisely the circulations of \(J-F\).
Applying the basis count to each component of \(J-F\) gives dimension
\(e(J)-|F|-v(J)+c(J-F)\), where \(c\) counts components.
Subtracting this from \(e(J)-v(J)+1\) gives \(\rk B_F=|F|-c(J-F)+1\).

Let \(A\) be a fundamental cycle matrix of \(S_G\).
For any subset \(F\subseteq E(S_G)\), let \(J_F\) be the multigraph
obtained from \(S_G\) by contracting each connected component of
\(S_G-F\) to a single vertex. For \(v\in V(S_G)\), let \(\bar v\)
denote the vertex of \(J_F\) corresponding to the component containing
\(v\). The edges of \(J_F\) are precisely the edges in \(F\): each
\(uv\in F\) joins \(\bar u\) and \(\bar v\), and is a loop if
\(\bar u=\bar v\). Each edge keeps its direction from \(S_G\).
For \(F'\subseteq F\), these contractions preserve
the number of components of \(S_G-F'\). Thus a fundamental cycle
matrix \(B\) of \(J_F\) satisfies
\begin{equation}\label{eq:contract}
   \rk B_{F'}=\rk A_{F'}\quad(F'\subseteq F),\qquad
   \rk B=\rk A_F .
\end{equation}

Suppose now that \(F\) contains an edge \(e_0\). Delete one edge of
\(P_{e_0}\) from \(G\). By criticality, the remaining graph admits an
\(H\)-coloring \(f\). Its labels on the branch vertices extend over
every thread \(P_e\) with \(e\notin F\).

Represent each label \(f(v)\in\Z_{2\ell}\) by an integer from \(0\) to \(2\ell-1\).
Choose \(y_{\bar v}\in\Z_\ell\) for each vertex \(\bar v\) of \(J_F\).
Add \(2y_{\bar v}\) to the labels of all branch vertices in the
corresponding component of \(S_G-F\). This preserves their parities.
For \(e=uv\in F\), the difference between the new labels at the ends
of \(P_e\) is \(f(v)-f(u)+2(y_{\bar v}-y_{\bar u})\).
Write \([c,d]_{\Z}=[c,d]\cap\Z\). By \eqref{eq:string}, these labels
extend over \(P_e\) if and only if
\begin{equation}\label{eq:interval}
 y_{\bar v}-y_{\bar u}\in[b_e,b_e+|P_e|]_{\Z}\pmod{\ell},\quad
 \text{where}\quad b_e=\frac{\ell\eta(P_e)-|P_e|-f(v)+f(u)}{2}.
\end{equation}
To obtain \eqref{eq:interval},
subtract \(f(v)-f(u)\) in \eqref{eq:string} and divide by two.
The prescribed parities make \(b_e\) an integer. Changing a
representative by \(2\ell\) changes \(b_e\) by a multiple of \(\ell\).

For every \(H\)-critical signed graph \(G\) and every
\(\varnothing\ne F\subseteq E(S_G)\), the system \eqref{eq:interval} has no solution.
Indeed, a solution would allow us to extend the new labels over every
\(P_e\) with \(e\in F\). For \(e=uv\notin F\), we have \(\bar u=\bar v\),
so both labels change by the same amount and still extend over \(P_e\).
The threads have disjoint interiors, so these extensions would give
an \(H\)-coloring of \(G\), a contradiction. If \(F=E(S_G)\), we may
start with \(f(v)=0\) or \(1\) according to the prescribed parity,
since there are no threads outside \(F\).

\subsection{Choosing edge weights and finding a cycle}\label{density-proof}

Vertex differences sum to zero modulo \(\ell\) around each cycle.
We seek real numbers \(u_e\) such that the corrected midpoints
\(b_e+\frac{|P_e|}{2}+\ell u_e\) have the same property.
To bound the corrections we use Barthe's choice of weights~\cite{Barthe}
and adapt the lattice argument of Alon, Buci\'c and Davies~\cite{ABD}
and Jafari~\cite[v3; v4, Appendix~A.2]{Jafari}.

\begin{lemma}\label{scaling}
Let \(B\) be an integer matrix of full row rank with columns
indexed by \(I\). For \(F\subseteq I\), let \(B_F\) be the submatrix
of columns indexed by \(F\). Let \(\lambda_e>0\) for \(e\in I\) and suppose that
\(\lambda(I)=\rk B\ge1\) and
\begin{equation}\label{eq:strict}
             \lambda(F)<\rk B_F
             \qquad(\varnothing\ne F\subsetneq I),
\end{equation}
where \(\lambda(F)=\sum_{e\in F}\lambda_e\).
\begin{enumerate}[label=\textup{(\roman*)},ref=\thetheorem(\roman*),leftmargin=*,nosep]
\item\label[lemma]{scaling-weights}
There is a positive diagonal matrix \(W=\diag(w_e:e\in I)\) such that
\(w_eK_{ee}=\lambda_e\) for all \(e\in I\), where
\(K=B^\T(BWB^\T)^{-1}B\).

\item\label[lemma]{scaling-approximation}
Fix such a \(W\). For any \(\symbolbold{m}\in\R^I\) and \(\ell>0\),
consider the problem
\begin{equation}\label{eq:nearest}
 \min_{\symbolbold{u}\in\R^I}\ \sum_{e\in I}\frac{u_e^2}{w_e}
 \qquad\text{subject to}\qquad
 B(\symbolbold{m}+\ell\symbolbold{u})\in\ell\Z^{\rk B}.
\end{equation}
The minimum is attained, and every minimizer satisfies
\(|u_e|\le\frac{\lambda_e}{2}\) for all \(e\in I\).

\item\label[lemma]{scaling-exchange}
If a minimizer satisfies \(u_e=\frac{\lambda_e}{2}\), then the vector
given by \(u'_j=u_j-w_jK_{je}\) for \(j\in I\) is also a minimizer.
\end{enumerate}
\end{lemma}

\begin{proof}
\textup{(i)} For positive diagonal \(W\), \(BWB^\T\) is positive definite.
Minimize
\(f(W)=\frac{\det(BWB^\T)}{\prod_{e\in I}w_e^{\lambda_e}}\).
Since \(\lambda(I)=\rk B\), rescaling \(W\) does not change \(f\).
Order and normalize the weights so that \(w_1\ge\cdots\ge w_s=1\),
where \(s=|I|\). If \(s=1\), the minimum is immediate. Otherwise
let \(\delta>0\) be the smallest gap in \eqref{eq:strict}.
For \(I_j=\{1,\ldots,j\}\), keeping each column that increases the
rank gives a basis \(D\) with \(|D\cap I_j|=\rk B_{I_j}\).
In the Cauchy--Binet formula~\cite{HJ} for
\(\det(BWB^\T)\), all terms are nonnegative and \((\det B_D)^2\ge1\).
Keeping the term for \(D\) and writing \(w_i=\prod_{j=i}^{s-1}\frac{w_j}{w_{j+1}}\) gives
\[
 f(W)\ge\frac{\prod_{e\in D}w_e}{\prod_{e\in I}w_e^{\lambda_e}}
 =\prod_{j=1}^{s-1}\left(\frac{w_j}{w_{j+1}}\right)^{\rk B_{I_j}-\lambda(I_j)}
 \ge w_1^\delta.
\]
Thus \(f\) attains its minimum: the normalized weights for which
\(f\) does not exceed its value at equal weights form a closed bounded set.

At a minimum, replace \(w_e\) by \((1+t)w_e\) for \(t>-1\).
By the matrix determinant lemma, this multiplies the numerator by
\(1+t w_eK_{ee}\) and the denominator by \((1+t)^{\lambda_e}\).
Thus \(1+t w_eK_{ee}\ge(1+t)^{\lambda_e}\), with equality at \(t=0\).
Equating derivatives there gives \(w_eK_{ee}=\lambda_e\).

\textup{(ii)} The feasible set in \eqref{eq:nearest} is closed and contains
\(-\frac{1}{\ell}\symbolbold{m}\). The sum of squares tends to infinity
as \(\|\symbolbold{u}\|\) tends to infinity, so a minimizer exists.

Fix a minimizer \(\symbolbold{u}\) and an index \(e\).
Since \(BWK=B\), column \(e\) of \(WK\) and the \(e\)th unit vector
have the same image under \(B\). Adding any real multiple of their
difference to \(\symbolbold{u}\) preserves the constraint.
The derivative of the sum of squares along this line is zero at
\(\symbolbold{u}\), so \(\sum_{j\in I}u_jK_{je}=\frac{u_e}{w_e}\).
Also, \(KWK=K\) gives \(\sum_{j\in I}w_jK_{je}^2=K_{ee}\).

Adding or subtracting column \(e\) of \(WK\) adds or subtracts
\(\ell\) times column \(e\) of \(B\) in the constraint.
Both choices are feasible since \(B\) is integral.
By minimality,
\[
 0\le\sum_{j\in I}\frac{(u_j\pm w_jK_{je})^2-u_j^2}{w_j}
 =K_{ee}\pm\frac{2u_e}{w_e}
 =\frac{\lambda_e\pm2u_e}{w_e}.
\]
The two signs give \(|u_e|\le\frac{\lambda_e}{2}\).

\textup{(iii)} If \(2u_e=\lambda_e\), the minus sign gives equality,
so subtracting column \(e\) of \(WK\) gives another minimizer.
\end{proof}

Jafari's box covering theorem~\cite[v3]{Jafari} also gives a feasible
vector with \(|u_e|\le\frac{\lambda_e}{2}\). For the equality cases we
need the change in each coordinate given by \Cref{scaling-exchange}.
We next show how an unsolvable system of path constraints yields a
cycle on which the path lengths have small sum.

\begin{lemma}\label{rounding}
Orient the edges of a connected multigraph \(J\) arbitrarily.
Let \(B\) be a fundamental cycle matrix of \(J\) and \(\ell\) an
integer with \(\ell\ge2\). For each edge \(e\), fix an integer \(b_e\)
and a path \(P_e\) of positive length. Suppose the system
\begin{equation}\label{eq:shift}
      y_v-y_u\in[b_e,b_e+|P_e|]_{\Z}\pmod{\ell}
                       \quad(e=uv\in E(J))
\end{equation}
has no solution in \(\Z_\ell\). Let the positive edge weights \(\lambda_e\) satisfy
\[
 \lambda(E(J))=\rk B,\qquad
 \lambda(F)<\rk B_F\quad(\varnothing\ne F\subsetneq E(J)).
\]
Put \(\mu_e=\ell\lambda_e-|P_e|\) and \(m_e=b_e+\frac{|P_e|}{2}\).
Choose \(W\) as in \Cref{scaling-weights} with \(I=E(J)\).
For each minimizer \(\symbolbold{u}\) of \eqref{eq:nearest}, there is a cycle
\(C\) in \(J\) with the following properties.
\begin{enumerate}[label=\textup{(\roman*)},ref=\thetheorem(\roman*),leftmargin=*,nosep]
\item\label[lemma]{rounding-weight}
\(\mu(C)=\sum_{e\in E(C)}\mu_e\ge2\).
\item\label[lemma]{rounding-equality}
If \(\mu(C)=2\), we can orient \(C\) so that
\(\tau_e u_e=\frac{\lambda_e}{2}\) for every \(e\in E(C)\), where
\(\tau_e=1\) if the direction of \(e\) agrees with the orientation of \(C\) and
\(\tau_e=-1\) otherwise.
\end{enumerate}
\end{lemma}

\begin{proof}
\textup{(i)} As \eqref{eq:shift} has no solution, \(J\) has an edge,
so \(\rk B=\lambda(E(J))>0\). Fix a minimizer \(\symbolbold{u}\) of
\eqref{eq:nearest}. We first choose integer representatives for the
intervals in \eqref{eq:shift}. On each fundamental cycle the signed
sum of \(m_e+\ell u_e\) is a multiple of \(\ell\). The unique nontree
edge of that cycle occurs in no other fundamental cycle and has
coefficient \(1\) or \(-1\). We may therefore shift its interval by
a multiple of \(\ell\) to make this sum zero. These shifts preserve
\eqref{eq:shift} and, since \(B\) is integral, the feasible set in
\eqref{eq:nearest}. Keeping \(b_e,m_e\) for the new left endpoints
and midpoints, we now have
\(B(\symbolbold{m}+\ell\symbolbold{u})=0\).

Consider the integer inequalities
\[
 b_e\le y_v-y_u\le b_e+|P_e|
 \qquad(e=uv).
\]
Any integer solution would give a solution of \eqref{eq:shift}
modulo \(\ell\), a contradiction.

Represent the upper bound by an arc from \(u\) to \(v\) of cost
\(b_e+|P_e|\), and the lower bound by the reverse arc of
cost \(-b_e\). If every directed closed walk had nonnegative
cost, the shortest distances from a fixed vertex would be finite
integers: \(J\) is connected, and removing a closed subwalk cannot
increase the cost. For each arc from \(u\) to \(v\) of cost \(c\),
the distances satisfy \(y_v\le y_u+c\). The two arcs of each edge
would therefore give both bounds, a contradiction.

Choose a directed closed walk of negative cost with the fewest arcs.
It has no repeated vertex apart from its ends, since splitting at a
repeated vertex would give a shorter such walk. The two arcs arising
from the same edge have total cost \(|P_e|>0\), so a two-arc walk of
this kind uses two distinct parallel edges. We have therefore found a
cycle \(C\) of \(J\), possibly a loop. Orient \(C\) as in the walk,
using the chosen arc to distinguish the two directions of a loop.

Since \(B(\symbolbold{m}+\ell\symbolbold{u})=0\), the entries of
\(\symbolbold{m}+\ell\boldsymbol{u}\) are differences of vertex values
by \Cref{residual-constraints}. Their signed sum around \(C\) is zero.
The forward and reverse costs of \(e\) are \(\frac{|P_e|}{2}+m_e\)
and \(\frac{|P_e|}{2}-m_e\), respectively. Thus the cost of \(C\) is
\[
 \sum_{e\in C}\left(\frac{|P_e|}{2}+\tau_e m_e\right)
 =\sum_{e\in C}\left(\frac{|P_e|}{2}-\ell\tau_e u_e\right).
\]
This is a negative integer, hence at most \(-1\).
By \Cref{scaling-approximation}, \(|u_e|\le\frac{\lambda_e}{2}\),
so each summand on the right is at least
\(\frac{|P_e|-\ell\lambda_e}{2}=-\frac{\mu_e}{2}\).
Thus \(-\frac{\mu(C)}{2}\le-1\), proving \(\mu(C)\ge2\).

\textup{(ii)} If \(\mu(C)=2\), the cost is exactly \(-1\).
Each summand must attain its lower bound, giving \(\tau_e u_e=\frac{\lambda_e}{2}\)
on every edge of \(C\).
\end{proof}

\subsection{A potential function and the two density bounds}\label{rank-bound}

For any graph \(G\), let \(c(G)\) denote the number of its connected components.
Its \emph{cycle rank} \(e(G)-v(G)+c(G)\) counts the edges outside a
spanning forest.

Let \(\displaystyle p_\ell(G)=\ell v(G)-(\ell-1)e(G)\).
For \(\ell=4\), this is exactly the potential \(p(G)=4v(G)-3e(G)\) of
Naserasr, Pham and Wang~\cite{NPW}.
We define the \emph{potential} of a graph \(G\) (with respect to \(\ell\)) as follows:
\begin{equation}\label{eq:rho}
 \rho(G)=p_\ell(G)-\ell c(G)
        =e(G)-\ell\bigl(e(G)-v(G)+c(G)\bigr).
\end{equation}
Adding isolated vertices leaves \(\rho(G)\) unchanged.
Let \(P_a(H)\) denote a graph obtained by adding a path of length
\(a\) between two distinct vertices of \(H\). All its edges and
internal vertices are new.
Adding this path increases the cycle rank by one if its ends lie in
the same component of \(H\) and leaves it unchanged otherwise. Hence
\[
 \rho(P_a(H))-\rho(H)=
 \begin{cases}
 a-\ell & \text{if the ends lie in the same component of }H,\\
 a & \text{if the ends lie in different components of }H.
 \end{cases}
\]

From here through \Cref{harmonic-section}, fix a signed graph \(G\)
critical for a positive odd cycle or a negative even cycle of length
\(\ell\). We now use \(H\) for a subgraph of \(G\).
For \(F\subseteq E(S_G)\), let \(H_F\) be the spanning subgraph of
\(G\) obtained by deleting the edges of each
thread \(P_e\) with \(e\in F\). Up to isolated vertices, \(H_F\) is
a subdivision of \(S_G-F\). Thus we lose \(L(F)\) edges and the cycle
rank drops by \(|F|-c(S_G-F)+1=\rk A_F\). By the definition of
the potential function as shown in \eqref{eq:rho},
\[
 \rho(H_F)-\rho(G)=\ell\,\rk A_F-L(F).
\]

\begin{lemma}[Gap Lemma]\label{local-rank}
Every proper subgraph \(H\) of \(G\) satisfies
\(\rho(H)\ge\rho(G)+2\). For connected \(H\), equality holds
if and only if \(G=P_{\ell-2}(H)\) for some choice of ends.
\end{lemma}

In general, equality holds if and only if the nontrivial components
of \(H\) can be ordered \(H_1,\ldots,H_r\), \(r\ge1\), so that adding
one path from each \(H_i\) to \(H_{i+1}\) (indices modulo \(r\)) to their
union gives \(G\). The paths have total length \(\ell-2\), their internal
vertices are new and pairwise distinct, and the two ends in each \(H_i\)
are distinct.

\begin{proof}[Proof of \Cref{local-rank}]
Since \(G\) has no isolated vertices, the proper subgraph \(H\)
omits at least one edge.
Let \(F=\{e\in E(S_G):P_e\not\subseteq H\}\).
Since every internal vertex of a thread has degree two, any cycle
containing an edge of a thread contains the entire thread. Thus every
edge in \(E(H)\setminus E(H_F)\) is a bridge of \(H\). Consequently,
\(H\) and \(H_F\) have the same cycles and the same cycle rank.
It follows that
\[
 \rho(H)-\rho(G)=\rho(H_F)-\rho(G)+e(H)-e(H_F)
                 \ge \rho(H_F)-\rho(G).
\]
It therefore suffices to bound the change in potential when we
delete whole threads. To obtain the strict rank inequalities in
\Cref{rounding}, choose \(F_0\subseteq F\) with \(L(F_0)>0\) so that
\(\alpha\coloneqq\frac{\rk A_{F_0}}{L(F_0)}\) is as small as possible.
Among all such sets, choose \(F_0\) with the fewest edges.
Every edge of \(S_G\) lies on a cycle, so no column of \(A\)
is zero. In particular, \(\alpha>0\).
Let \(B\) be a fundamental cycle matrix of
\(J_{F_0}\) and set \(\lambda_e=\alpha |P_e|\) for \(e\in F_0\).
By \eqref{eq:contract}, \(\lambda(F_0)=\rk B\).
If \(F'\subsetneq F_0\) and \(L(F')>0\), its ratio exceeds
\(\alpha\) since it has fewer edges. Hence
\(\lambda(F')<\rk A_{F'}=\rk B_{F'}\).

By \Cref{residual-constraints}, \eqref{eq:interval} has no solution
with \(F_0\) in place of \(F\). The weights \(\lambda_e\) satisfy both rank conditions, so
\Cref{rounding-weight} gives a cycle \(C\) in \(J_{F_0}\) with
\[
 \sum_{e\in E(C)}(\ell\lambda_e-|P_e|)
 =(\ell\alpha-1)L(C)\ge2,\qquad L(C)=L(E(C)).
\]
Thus \(\ell\alpha-1>0\). Since \(\rk A_F\ge\alpha L(F)\)
and \(E(C)\subseteq F_0\subseteq F\), we have
\[
 \rho(H_F)-\rho(G)=\ell\,\rk A_F-L(F)
 \ge(\ell\alpha-1)L(F)\ge(\ell\alpha-1)L(C)\ge2.
\]

If \(\rho(H)=\rho(G)+2\), equality in the first comparison gives
\(E(H)=E(H_F)\). Since \(\ell\alpha-1>0\), the last display gives
\(L(F)=L(C)\). Every thread has positive length, so \(E(C)=F_0=F\).
The connected graph \(J_F\) is therefore the cycle \(C\), possibly a
loop or two parallel edges. By \eqref{eq:contract}, \(\rk A_F=1\),
and hence \(2=\ell-L(F)\).

Each component of \(S_G-F\) has exactly two incidences with edges of
\(F\), counting a loop of \(J_F\) twice. No component is a single
vertex, since \(S_G\) has minimum degree three. The two incidences
are at distinct vertices: for a loop of \(J_F\) this follows because
\(S_G\) is loopless; otherwise a common end would be a cut vertex of
\(S_G\). Thus \(F\) is a matching. Restoring the threads in the cyclic
order of \(J_F\) joins the nontrivial components of \(H\) as claimed.

Conversely, discard any isolated vertices of \(H\), which do not
affect its potential. Only the last added path increases the cycle rank, so
\(\rho(G)-\rho(H)=(\ell-2)-\ell=-2\). For connected \(H\) we add
a single path of length \(\ell-2\).
\end{proof}

Since \(G\) is connected, \(p_\ell(H)-p_\ell(G)=
\rho(H)-\rho(G)+\ell(c(H)-1)\). If \(G=P_{\ell-2}(H)\), then
\(H\) is connected, since otherwise the added path would contain a
bridge of \(G\). Thus for every proper subgraph \(H\) with \(v(H)>0\),
\Cref{local-rank} and integrality give
\[
 \begin{cases}
 p_\ell(H)=p_\ell(G)+2 & \text{if }G=P_{\ell-2}(H),\\
 p_\ell(H)\ge p_\ell(G)+3 & \text{otherwise}.
 \end{cases}
\]

\begin{proof}[Proof of \Cref{minimum-density}: the two lower bounds]
Apply \Cref{local-rank} to the spanning edgeless subgraph \(H\).
Then \(0=\rho(H)\ge\rho(G)+2\). Equality would require \(H\) to
have a component containing an edge. Since \(\rho(G)\) is an integer,
\(\rho(G)\le-3\). By \eqref{eq:rho}, this is equivalent to
\(e(G)\ge\frac{\ell}{\ell-1}v(G)-\frac{\ell-3}{\ell-1}\).
By \Cref{thread-properties}, \(e(G)-v(G)\ge2\), so
\[
 v(G)\le(\ell-1)(e(G)-v(G))+\ell-3
 \le\frac{3\ell-5}{2}(e(G)-v(G)).
\]
Rearranging gives \(e(G)\ge\frac{3\ell-3}{3\ell-5}v(G)\).
Equality in either bound requires \(\rho(G)=-3\).
\end{proof}

\subsection{Equality forces a cubic skeleton with a Hamilton cycle}\label{equality}

Assume \(\rho(G)=-3\). Call positive edge weights
\(\symbolbold{\mu}\) on \(S_G\) \emph{admissible} if
\begin{equation}\label{eq:capacity}
       \mu(E(S_G))=3,\qquad \mu(F)<\rho(H_F)-\rho(G)
                    \quad(\varnothing\ne F\subsetneq E(S_G)).
\end{equation}
Here \(\mu(F)=\sum_{e\in F}\mu_e\). Set \(\lambda_e=\frac{|P_e|+\mu_e}{\ell}\).
Then \(\lambda(E(S_G))=\frac{e(G)+3}{\ell}=\rk A\), and
\(\mu(F)<\ell\,\rk A_F-L(F)\) gives \(\lambda(F)<\rk A_F\).

For \(F=E(S_G)\), we have \(J_F=S_G\), and \eqref{eq:interval} has
no solution by \Cref{residual-constraints}. Thus for every admissible
\(\symbolbold{\mu}\) we may use \Cref{rounding} with \(J=S_G\),
\(B=A\), the midpoints from \eqref{eq:interval} and the matrix \(W\)
given by \Cref{scaling-weights} for these \(\lambda_e\). Each minimizer
\(\symbolbold{u}\) of \eqref{eq:nearest} gives a cycle \(C\) with
\(\mu(C)\ge2\), since \(\ell\lambda_e-|P_e|=\mu_e\).
We call \(e\) \emph{saturated} if \(|u_e|=\frac{\lambda_e}{2}\).

\begin{lemma}\label{cubic}
Suppose that \(\rho(G)=-3\). Then the following hold.
\begin{itemize}[nosep]
\item The skeleton \(S_G\) is simple, cubic and \(3\)-edge-connected.
\item For the admissible weights \(\mu_e=\frac{2}{v(S_G)}\), every
minimizer of \eqref{eq:nearest} yields an oriented
Hamilton cycle \(C\) with
\(\tau_e u_e=\frac{\lambda_e}{2}\) for every \(e\in E(C)\).
\end{itemize}
\end{lemma}

\begin{proof}
Give each vertex weight \(\frac{3}{v(S_G)}\) and divide it equally
among its incident edges. Thus each edge \(e=vw\) receives
\begin{equation}\label{eq:mu}
      \mu_e=\frac{3}{v(S_G)}
           \left(\frac{1}{\deg_{S_G}(v)}+\frac{1}{\deg_{S_G}(w)}\right).
\end{equation}
The total weight is three. Fix \(\varnothing\ne F\subsetneq E(S_G)\).
If \(\rho(H_F)-\rho(G)=2\), then \(F\) is a matching by the equality
argument in \Cref{local-rank}. Each vertex contributes to at most one
edge of \(F\), so
\(\mu(F)\le \frac{3}{v(S_G)}\sum_{v\in V(S_G)}\frac{1}{\deg_{S_G}(v)}\le1\).
Otherwise, \Cref{local-rank} and integrality give
\(\rho(H_F)-\rho(G)\ge3>\mu(F)\), since \(F\) is proper and all
weights are positive.
Thus \(\symbolbold{\mu}\) is admissible. For any cycle \(C\), summing
\eqref{eq:mu} gives
\(\mu(C)=\frac{6}{v(S_G)}\sum_{w\in V(C)}\frac{1}{\deg_{S_G}(w)}
\le\frac{2v(C)}{v(S_G)}\le2\).
For each minimizer, \Cref{rounding-weight} gives a cycle of
weight at least two. Thus both inequalities are equalities for this
cycle. It contains every vertex, and every vertex has degree three.
Consequently \(\mu_e=\frac{2}{v(S_G)}\) for each edge. Since
\(\mu(C)=2\), \Cref{rounding-equality} gives
\(\tau_e u_e=\frac{\lambda_e}{2}\) for every \(e\in E(C)\).

To rule out a two-edge cut, we use Jafari's argument~\cite[v4]{Jafari}.
Suppose \(\{e_1,e_2\}\) is such a cut. Decrease \(\mu_{e_1}\) by
\((e(S_G)-1)\varepsilon\) and increase every other edge weight by
\(\varepsilon>0\). The total weight remains three. Every Hamilton
cycle meets both sides of the cut and crosses it an even number of
times. It therefore uses both cut edges. Counting \(e_1\) and the
other \(v(S_G)-1\) edges of the cycle, its new weight is
\(2-(e(S_G)-v(S_G))\varepsilon<2\), since \(S_G\) is cubic.
For sufficiently small \(\varepsilon\), all weights remain positive,
the strict inequalities in \eqref{eq:capacity} still hold, and every
shorter cycle still has weight less than two. Such a choice is possible
since there are only finitely many edge sets and cycles. With the new
weights and the corresponding \(W\), \Cref{rounding-weight} still
gives a cycle of weight at least two, a contradiction.
Thus \(S_G\) is \(3\)-edge-connected.
Parallel edges between \(v,w\) would leave at most two edges joining
\(\{v,w\}\) to the remaining vertices, so \(S_G\) is simple.
\end{proof}

\subsection{Harmonic functions and the structure of the skeleton}\label{harmonic-section}

Continue to assume \(\rho(G)=-3\). Take \(\mu_e=\frac{2}{v(S_G)}\)
from \Cref{cubic} and recall from
\Cref{equality} that \(\lambda_e=\frac{|P_e|+\mu_e}{\ell}\).
Choose \(W,K\) for \(A\) as in \Cref{scaling-weights}.
If a minimizer has \(u_e=\frac{\lambda_e}{2}\), then
\Cref{scaling-exchange} gives another minimizer with
\(u'_j=u_j-w_jK_{je}\).
To determine which edges remain saturated, we express the changes
on \(S_G-e\) as differences of a function on its vertices.

\begin{lemma}\label{harmonic}
Let \(e\) be directed from \(v\) to \(w\) in \(S_G\).
There exists \(\psi:V(S_G)\to\R\) such that
\begin{itemize}[topsep=2pt,itemsep=1pt,parsep=0pt]
\item \(\psi(w)-\psi(v)=1-\lambda_e>0\).
\item If an edge \(j\) of \(S_G-e\) is directed from \(a\) to \(b\), then
\(\psi(a)-\psi(b)=w_jK_{je}\).
\item For each \(a\notin\{v,w\}\), \(\psi(a)\) is the weighted average
of the values of \(\psi\) at its neighbors in \(S_G-e\), with weight
\(\frac{1}{w_j}\) on edge \(j\).
\end{itemize}
Moreover, \(|K_{je}|<K_{jj}\) for every edge \(j\) of \(S_G-e\).
\end{lemma}

\begin{proof}
By the definition of \(K\),
\[
 AWK=AWA^\T(AWA^\T)^{-1}A=A.
\]
Thus column \(e\) of \(I-WK\), where \(I\) is the identity matrix,
lies in the kernel of \(A\). By \Cref{residual-constraints},
its entries are differences of vertex values \(\psi\).
On \(e\), \Cref{scaling-weights} gives
\(\psi(w)-\psi(v)=1-w_eK_{ee}=1-\lambda_e>0\), since
\(\lambda_e<\rk A_{\{e\}}=1\). For an edge \(j\) of \(S_G-e\) directed
from \(a\) to \(b\), the \(j\)th coordinate gives \(\psi(b)-\psi(a)=-w_jK_{je}\).

Column \(e\) of \(K\) is a linear combination of the transposed rows
of \(A\), so it is a circulation. Deleting \(e\) removes an outgoing
value \(K_{ee}\) at \(v\) and an incoming value \(K_{ee}\) at \(w\).
Each remaining edge \(j=ab\) contributes
\(\frac{\psi(a)-\psi(b)}{w_j}\) to the outgoing sum minus the
incoming sum at \(a\), in either orientation. These contributions
sum to \(K_{ee}\) at \(w\), to \(-K_{ee}\) at \(v\), and to zero
elsewhere. The zero sum gives the weighted average at each other vertex.

If \(K_{je}\ne0\), choose \(t\) strictly between the values of \(\psi\)
at the ends of \(j\). Sum these contributions over
\(X=\{a:\psi(a)>t\}\). Internal terms cancel, and each edge \(i\)
leaving \(X\) in \(S_G-e\) contributes \(|K_{ie}|>0\).
Since \(j\) crosses the cut, the sum is positive. Thus \(w\in X\),
\(v\notin X\), and the sum is \(K_{ee}\). At least three edges cross
this cut in \(S_G\) by \Cref{cubic}, so at least two remain in
\(S_G-e\). Hence \(|K_{je}|<K_{ee}\), also true when \(K_{je}=0\)
since \(w_eK_{ee}=\lambda_e>0\). Interchanging \(e,j\) in this
argument and using \(K_{ej}=K_{je}\) gives \(|K_{je}|<K_{jj}\).
\end{proof}

\begin{lemma}\label{skeleton}
If \(\rho(G)=-3\), then \(S_G\) is isomorphic to \(K_4\).
\end{lemma}

\begin{proof}
Fix a minimizer \(\symbolbold{u}\) of \eqref{eq:nearest} for \(B=A\).
By \Cref{cubic}, an oriented Hamilton cycle \(C\) satisfies
\(\tau_j u_j=\frac{\lambda_j}{2}\) for \(j\in E(C)\).
Label its vertices \(v_0,v_1,\ldots\) in cyclic order and direct
each edge \(v_iv_{i+1}\) from \(v_i\) to \(v_{i+1}\).
Keep the orientation of each fundamental cycle used to define \(A\).
Reversing an edge \(j\) negates its column in \(A\) and the difference
in \eqref{eq:interval}. For the reversed edge we may therefore use
the interval \([-b_j-|P_j|,-b_j]_{\Z}\) modulo \(\ell\), with
midpoint \(-m_j\).
Negating \(u_j\) as well preserves \(A(\symbolbold{m}+\ell\symbolbold{u})\).
Since \((-u_j)^2=u_j^2\), it also preserves the weighted sum
\(\sum_{e\in E(S_G)}\frac{u_e^2}{w_e}\) in \eqref{eq:nearest}.
This reversible change preserves minimizers.
The matrix \(AWA^\T\) is unchanged. Negating row and column \(j\)
of \(K\) leaves its diagonal unchanged. Thus the same
\(W\) works. We now have \(u_j=\frac{\lambda_j}{2}\) on \(C\).

Take \(e=v_0v_1\). By \Cref{scaling-exchange}, there is a minimizer
\(\symbolbold{u}'\) with \(u'_j=\frac{\lambda_j}{2}-w_jK_{je}\) on \(C\).
Applying \Cref{scaling-approximation} to \(\symbolbold{u}'\) gives
\(|u'_j|\le\frac{\lambda_j}{2}\). Hence \(0\le w_jK_{je}\le\lambda_j\).
Since \(\lambda_j=w_jK_{jj}\) by \Cref{scaling-weights}, we have
\(0\le K_{je}\le K_{jj}\), with strict upper bound for \(j\ne e\)
by \Cref{harmonic}. Hence for \(j\ne e\) on \(C\), we have
\(-\frac{\lambda_j}{2}<u'_j\le\frac{\lambda_j}{2}\), and so
\begin{equation}\label{eq:stays}
   j\in E(C)\setminus\{e\}\quad\Longrightarrow\quad
   \left(|u'_j|=\frac{\lambda_j}{2}\ \Longleftrightarrow\ K_{je}=0\right).
\end{equation}

Let \(\psi\) be the function in \Cref{harmonic} for \(e=v_0v_1\).
For \(j=v_iv_{i+1}\) on \(C-e\),
\(\psi(v_i)-\psi(v_{i+1})=w_j K_{je}\ge0\) by \Cref{harmonic}.
Thus \(\psi\) is nonincreasing from \(v_1\) to \(v_0\) along \(C-e\).
Since this path spans \(S_G\), \(\psi(v_1)\) is the maximum value of \(\psi\).
If \(\psi(v_1)=\psi(v_2)\), then \(v_2\) also attains the maximum. Its value is
a weighted average with positive weights, so every neighbor, including
\(v_3\), has the same value. Continuing along the path gives
\(\psi(v_0)=\psi(v_1)\), contrary to \(\psi(v_1)-\psi(v_0)=1-\lambda_e>0\).
Thus \(\psi(v_1)>\psi(v_2)\). By the weighted average condition at \(v_2\),
one neighbor has value less than \(\psi(v_2)\). Since \(\psi(v_0)\) is
the minimum, \(\psi(v_0)<\psi(v_2)\).

Since \(\psi(v_1)>\psi(v_2)\), we have \(K_{v_1v_2,e}>0\).
By \eqref{eq:stays}, \(v_1v_2\) is not saturated for \(\symbolbold{u}'\).
Let \(C'\) be a Hamilton cycle saturated for \(\symbolbold{u}'\),
as given by \Cref{cubic}. Since \(C'\) avoids \(v_1v_2\) and \(v_2\)
has degree three, it uses both other edges at \(v_2\), including \(v_2v_3\). Thus
\eqref{eq:stays} gives \(K_{v_2v_3,e}=0\), so \(\psi(v_2)=\psi(v_3)\).

By monotonicity, the vertices with value \(\psi(v_2)\) form a block
\(v_2,\ldots,v_s\) with \(3\le s<v(S_G)\), indices read cyclically.
The edges outside \(C\) form a perfect matching.
At \(v_s\), one cycle neighbor has the same value and the other
has smaller value. The matching neighbor must therefore have larger
value. Only \(v_1\) does. Similarly, the matching neighbor of \(v_2\)
has smaller value; see \Cref{level-set}.

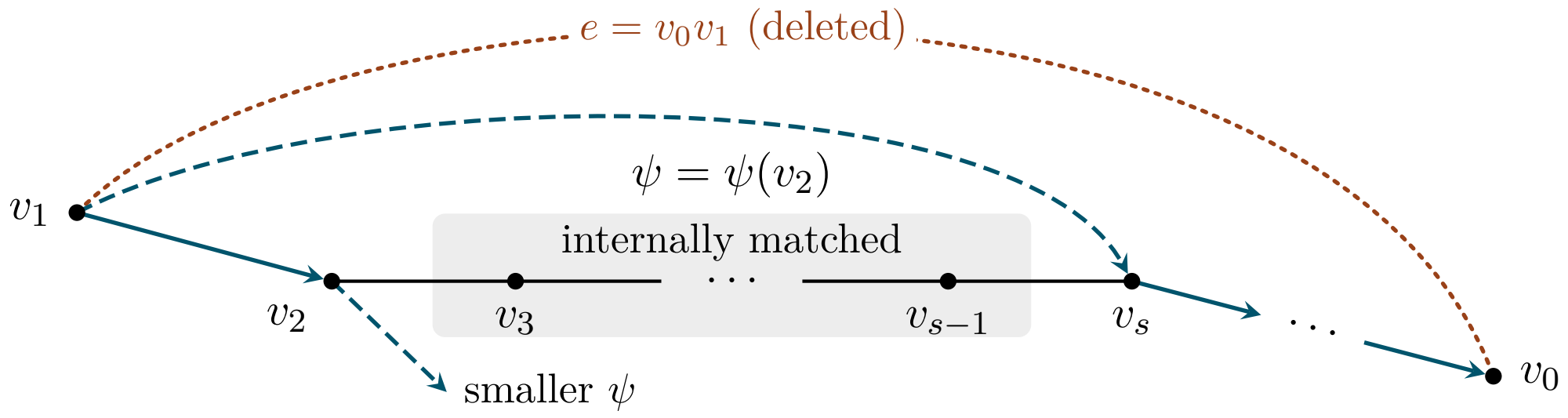
\begin{figure}[!ht]
\centering
\begin{tikzpicture}[
  x=1cm,y=.89cm,font=\small,>=stealth,
  vertex/.style={circle,fill=black,inner sep=0pt,minimum size=4pt},
  cycle edge/.style={line width=.8pt},
  flow/.style={line width=1pt,markededge,->,shorten >=2pt},
  mate/.style={flow,dash pattern=on 4pt off 2pt},
  deleted/.style={inputpath,line width=1pt,dotted,line cap=round}]
\coordinate (source) at (0,.65);
\coordinate (first) at (2.15,0);
\coordinate (left) at (3.7,0);
\coordinate (right) at (7.35,0);
\coordinate (last) at (8.9,0);
\coordinate (sink) at (11.95,-.9);
\coordinate (low) at (3.12,-1.05);
\draw[deleted] (source) .. controls (2.1,3.05) and (10.55,3.35) ..
  node[pos=.46,fill=white,inner sep=2pt,font=\footnotesize]
    {\(e=v_0v_1\) (deleted)} (sink);
\fill[black!7,rounded corners=3pt] (3,-.53) rectangle (8.05,.64);
\draw[cycle edge] (first) -- (4.93,0) (6.12,0) -- (last);
\node at (5.525,0) {\(\cdots\)};
\node[font=\footnotesize] at (5.525,.37) {internally matched};
\draw[flow] (source) -- (first);
\draw[flow,shorten >=0pt] (last) -- (9.99,-.32);
\path (last) -- node[midway,sloped] {\(\cdots\)} (sink);
\draw[flow] (10.86,-.58) -- (sink);
\draw[mate] (source) .. controls (2.2,1.94) and (7.95,1.94) .. (last);
\draw[mate,shorten >=0pt] (first) -- (low);
\node[vertex,label=left:\(v_1\)] at (source) {};
\node[vertex,label=below left:\(v_2\)] at (first) {};
\node[vertex,label=below:\(v_3\)] at (left) {};
\node[vertex,label=below:\(v_{s-1}\)] at (right) {};
\node[vertex,label=below:\(v_s\)] at (last) {};
\node[vertex,label=right:\(v_0\)] at (sink) {};
\node[right,font=\footnotesize] at (low) {smaller \(\psi\)};
\node at (5.525,1.01) {\(\psi=\psi(v_2)\)};
\end{tikzpicture}
\caption{A level set of \(\psi\) in \(S_G-e\) (\Cref{skeleton}).
The dotted edge is deleted. Arrows indicate strict decrease of \(\psi\);
dashed edges belong to the matching. The path from \(v_s\) to \(v_0\)
may be a single edge. For \(s\ge4\), the shaded set has edge boundary
\(\{v_2v_3,v_{s-1}v_s\}\).}
\label{level-set}
\end{figure}

Each vertex in \(X=\{v_3,\ldots,v_{s-1}\}\) has two cycle neighbors
of the same value as itself. The weighted average condition forces
its matching neighbor to have this value too. That neighbor lies in
\(X\), since \(v_2,v_s\) are matched outside. If \(X\ne\varnothing\), only
\(v_2v_3\) and \(v_{s-1}v_s\) leave \(X\) in \(S_G\), contrary to
the \(3\)-edge-connectivity in \Cref{cubic}.
Thus \(s=3\) and \(v_1\) is matched to \(v_3\).

Repeat this argument for each edge of \(C\), always starting
from the same minimizer \(\symbolbold{u}\).
Each \(v_i\) is matched to \(v_{i+2}\), whose mate is \(v_{i+4}\).
Since each vertex has a unique neighbor in the perfect matching,
we have \(v_i=v_{i+4}\). As the indices are taken modulo \(v(S_G)\),
it follows that \(v(S_G)\) divides four. Since \(S_G\) is simple and
cubic, it has at least four vertices. Thus \(v(S_G)=4\), and hence
\(S_G\) is isomorphic to \(K_4\).
\end{proof}

We proved \(\rho(G)\le-3\) at the end of \Cref{rank-bound}.
Since \(\rho(G)\) is an integer, \Cref{skeleton} gives \(\rho(G)\le-4\)
if \(G\) is not a subdivision of \(K_4\).

\subsection{Critical subdivisions of \texorpdfstring{\(K_4\)}{K4}}\label{extremal}

Let \(H\) be a positive odd cycle or a negative even cycle of length
\(\ell\). The \emph{dual graph} \(G^*\) of a connected plane graph \(G\)
has one vertex per face and one edge per edge of \(G\) joining the faces
on its two sides. Write \(C_i\) for the boundary walk of face \(i\)
and \(\partial I\) for the edges with exactly one side in the face set \(I\).

For \(H=C_{2k+1}\), assume \(G\) has no negative cycle and switch it
to be all-positive before computing \(\eta\). For \(H=C_{-2k}\),
assume \(G\) is bipartite. By planar duality~\cite{LNWZ}, an
\(H\)-coloring exists precisely when the dual has an orientation with
\(d^+(i)-d^-(i)\equiv\ell\eta(C_i)\pmod{2\ell}\) at each face \(i\).
Given an \(H\)-coloring \(f\), orient each facial boundary walk so
that the face lies on its left.
Suppose that \(uv\) is an edge of the boundary walk of face \(i\),
directed from \(u\) to \(v\). If
\(f(v)-f(u)\equiv\ell\eta(uv)+1\pmod{2\ell}\), direct the corresponding
dual edge away from \(i\); otherwise, direct it towards \(i\).
Thus the sum of the \(\pm1\) terms in \eqref{eq:edge-labels} along the
boundary walk of face \(i\) is \(d^+(i)-d^-(i)\).
A bridge occurs twice in opposite directions, so its dual loop
contributes once to each degree. Conversely, the congruences make the
label changes sum to zero modulo \(2\ell\) around every face, hence
around every cycle by cancellation. Starting at one vertex, we can
therefore assign labels along paths independently of the choice of path.

The \emph{winding number} of face \(i\) is
\(w_i=\frac{d^+(i)-d^-(i)}{\ell}\). Since
\(\ell\eta(C_i)\equiv |C_i|\pmod2\), the prescribed imbalance
\(\ell w_i\) has the parity of the dual degree whenever
\(w_i\equiv\eta(C_i)\pmod2\). Applying Hakimi's orientation theorem
to the dual gives the following criterion.

\begin{lemma}[{\mbox{\cite{Hakimi,LSWW}}}]\label{face-windings}
Let \(G\) be a connected signed plane graph with no negative cycle
if \(H\) is positive and no odd cycle if \(H\) is negative.
Then \(G\) admits a homomorphism to \(H\) if and only if its faces
admit integers \(w_i\) with
\(w_i\equiv\eta(C_i)\pmod 2\), \(\sum_i w_i=0\), and
\begin{equation}\label{eq:face-test}
 \ell\left|\sum_{i\in I}w_i\right|\le|\partial I|
                \qquad\text{for every set \(I\) of faces}.
\end{equation}
\end{lemma}

Under the girth conditions in \Cref{criticality},
\(|\partial I|\ge\ell\) whenever \(\sum_{i\in I}\eta(C_i)\) is odd.
Indeed, summing the facial walks modulo two cancels internal edges,
leaving the even subgraph \(\partial I\). Its decomposition into
edge-disjoint cycles must include one with \(\eta=1\).
Consequently, an \(H\)-critical plane graph has at least four faces
with \(\eta(C_i)=1\). Their number is even since each edge is counted
twice. If there were none, we could set all \(w_i=0\); if there were
two, we could give them \(+1,-1\) and the others zero. Either choice
satisfies \eqref{eq:face-test}, contradicting criticality.

In a subdivision of \(K_4\), we call the subdivided triangles and
quadrilaterals \emph{triangles} and \emph{quadrilaterals}.

\begin{observation}\label{subdivisions}
Let \(G\) be a signed subdivision of \(K_4\). Then \(G\) is \(H\)-critical
if and only if each triangle has the same sign and length parity as \(H\),
each triangle has length at least \(\ell\), and each quadrilateral
has length at most \(2\ell-2\).
\end{observation}

\begin{proof}
If \(G\) is \(H\)-critical, the four facial triangles have \(\eta=1\)
by the argument after \Cref{face-windings}, giving the triangle conditions.
Under these conditions the quadrilaterals, as symmetric differences
of two triangles, are positive and even.

Assume the triangle conditions hold. In any \(H\)-coloring, the four
triangles have odd winding numbers. Two have the same sign. Their
common path cancels, so their quadrilateral goes around \(H\) at
least twice and has length at least \(2\ell\). Conversely, given such
a quadrilateral, assign winding number \(1\) to the two faces on one
side and \(-1\) to the others. In \Cref{face-windings}, the triangle
conditions suffice for singletons, and the only pairs with nonzero
sum have this quadrilateral as their boundary. Thus \(G\) is colorable.

Delete an edge of the subdivided side \(ab\). Apart from the remaining
segments of this side, we have three paths between the other two
branch vertices. The paths through \(a\) and \(b\) have the same sign
and length parity, since their union is a positive even quadrilateral.
Color the triangle formed by the shorter of these paths and the third
path. The longer path can follow the same walk as the shorter one with
backtracks inserted, keeping the switches at its ends. Color the
remaining segments from \(a\) and \(b\). Thus \(G\) is critical exactly
when all quadrilaterals have length at most \(2\ell-2\).
\end{proof}

\begin{proof}[Proof of \Cref{minimum-density}: the equality cases]
Suppose \(G\) attains either bound. Then \(\rho(G)=-3\)
by the first part of the proof, and by \Cref{skeleton}
\(S_G\) is isomorphic to \(K_4\). Thus \(e(G)-v(G)=2\) and \eqref{eq:rho} gives
\(e(G)=3\ell-3\). \Cref{subdivisions} gives face lengths
\(\ell+2t_i\) with \(t_i\) nonnegative integers. These lengths sum to
\(6\ell-6\), so \(\sum_i t_i=\ell-3\). Each edge belongs to two of the
three quadrilaterals. Their lengths thus also sum to \(6\ell-6\).
Each is at most \(2\ell-2\), so all three have length \(2\ell-2\).
The symmetric difference of the boundaries of faces \(i\) and \(j\)
is a quadrilateral. Their common path therefore has length
\(\frac{(\ell+2t_i)+(\ell+2t_j)-(2\ell-2)}{2}=1+t_i+t_j\).

Thus the underlying graph is \(K_4(t_1,t_2,t_3,t_4)\).
Its signature agrees with \Cref{extremal-family} on all triangles by
\Cref{subdivisions}, hence on all cycles. Switching the same spanning
tree positive in both signatures makes each remaining edge carry the
sign of its fundamental cycle. Thus \(G\in\Ecal_\ell\).

Conversely, each member of \(\Ecal_\ell\) is \(H\)-critical by
\Cref{subdivisions}, and its \(3\ell-3\) edges and \(3\ell-5\)
vertices give equality in both bounds in \Cref{minimum-density}.
\end{proof}

\section{Extremal constructions and asymptotic density}\label{asymptotics}

\subsection{Minimum density with and without subdivisions of \texorpdfstring{\(K_4\)}{K4}}

Up to isomorphism and switching, \(\Ecal_\ell\)
is indexed by partitions of \(\ell-3\) into at most four parts.
Pad with zeros to obtain the weights in \Cref{extremal-family}:
automorphisms of \(K_4\) permute its faces arbitrarily, and triangle
lengths \(\ell+2t_i\) recover the weights. In \(K_4(\ell-3,0,0,0)\),
a vertex is adjacent to all three corners of a triangle with sides
of length \(\ell-2\).

\begin{proof}[Proof of \Cref{outside-k4}]
Suppose \(e(G)-v(G)=2\). By \Cref{thread-properties}, \(v(S_G)\le4\)
and \(e(S_G)\le6\), so \(S_G\) is planar. By Euler's formula and the
argument after \Cref{face-windings}, \(G\) has four faces, all with \(\eta=1\).
Suppose faces \(1,2\) share no edge. Set \(w_1=w_2=1\) and \(w_3=w_4=-1\).
We verify \(\ell\left|\sum_{i\in I}w_i\right|\le|\partial I|\)
for every set \(I\) of faces. By taking complements, it suffices to
check singletons and pairs. Each \(|\partial\{i\}|=|C_i|\ge\ell\).
For pairs of opposite signs the sum is zero. Since \(C_1,C_2\) share no edge,
\[
 |\partial\{1,2\}|=|\partial\{3,4\}|=|C_1|+|C_2|\ge2\ell.
\]
Hence \Cref{face-windings} gives an \(H\)-coloring, a contradiction.
Thus the four faces of \(S_G\) are pairwise adjacent.
Since \(S_G^*\) has at most six edges, it is isomorphic to \(K_4\).
By self-duality of \(K_4\), so is \(S_G\).

Consequently, if \(G\) is not a subdivision of \(K_4\), then \(e(G)-v(G)\ge3\)
and \(\rho(G)\le-4\) by \Cref{thread-properties,skeleton}. Hence
\[
 v(G)\le(\ell-1)(e(G)-v(G))+\ell-4
       \le\frac{4\ell-7}{3}(e(G)-v(G)).
\]
The last inequality uses \(\ell\ge4\): since \(e(G)-v(G)\ge3\),
we have \(\ell-4\le\frac{\ell-4}{3}(e(G)-v(G))\).
Rearranging gives \(e(G)\ge\frac{4\ell-4}{4\ell-7}v(G)\).

To attain equality, let \(F=D^*\), where \(D\) is obtained from the plane
\(K_{2,3}\) with parts \(\{v_1,v_2\}\) and \(\{u_1,u_2,u_3\}\) by replacing
each edge with the number of parallel edges shown in \Cref{dual-example}.
For odd \(\ell\), also add the edge \(u_1u_3\).

\begin{figure}[!ht]
\centering
\begin{tikzpicture}[
  x=1cm,y=1cm, line cap=round, font=\small,
  point/.style={circle,fill=black,inner sep=1.65pt},
  mult/.style={midway,sloped,fill=white,inner sep=1.7pt}]
  \coordinate (a) at (-3.2,0);
  \coordinate (x) at (3.2,0);
  \coordinate (u) at (0,1.6);
  \coordinate (v) at (0,0);
  \coordinate (w) at (0,-1.6);
  \draw[semithick] (a) -- node[mult] {\(\ell-2\)} (u)
                       -- node[mult] {\(\ell-2\)} (x);
  \draw[semithick] (a) -- node[mult] {\(\lfloor\frac{\ell}{2}\rfloor\)} (v)
                       -- node[mult] {\(\lceil\frac{\ell}{2}\rceil\)} (x);
  \draw[semithick] (a) -- node[mult] {\(\lfloor\frac{\ell}{2}\rfloor\)} (w)
                       -- node[mult] {\(\lfloor\frac{\ell}{2}\rfloor\)} (x);
  \draw[dashed,thick,inputpath] (u) .. controls (6.1,2.3) and (6.1,-2.3) ..
    node[midway,right] {\(1\) if \(\ell\) is odd} (w);
  \node[point,label=left:\(v_1\)] at (a) {};
  \node[point,label=below right:\(v_2\)] at (x) {};
  \node[point,label=above:\(u_1\)] at (u) {};
  \node[point,label=above:\(u_2\)] at (v) {};
  \node[point,label=below:\(u_3\)] at (w) {};
  \foreach \region/\xx/\yy in {a/-4.2/0,b/4.05/0,x/0/.88,y/0/-.8}
    \node[markededge] at (\xx,\yy) {\(\region\)};
\end{tikzpicture}
\caption{The dual \(D\) of the planar example in \Cref{outside-k4}.
Numbers give edge multiplicities. The regions marked \(a,b,x,y\)
correspond to vertices of \(F\). For even \(\ell\), the dashed edge
is absent and \(a=b\).}
\label{dual-example}
\end{figure}
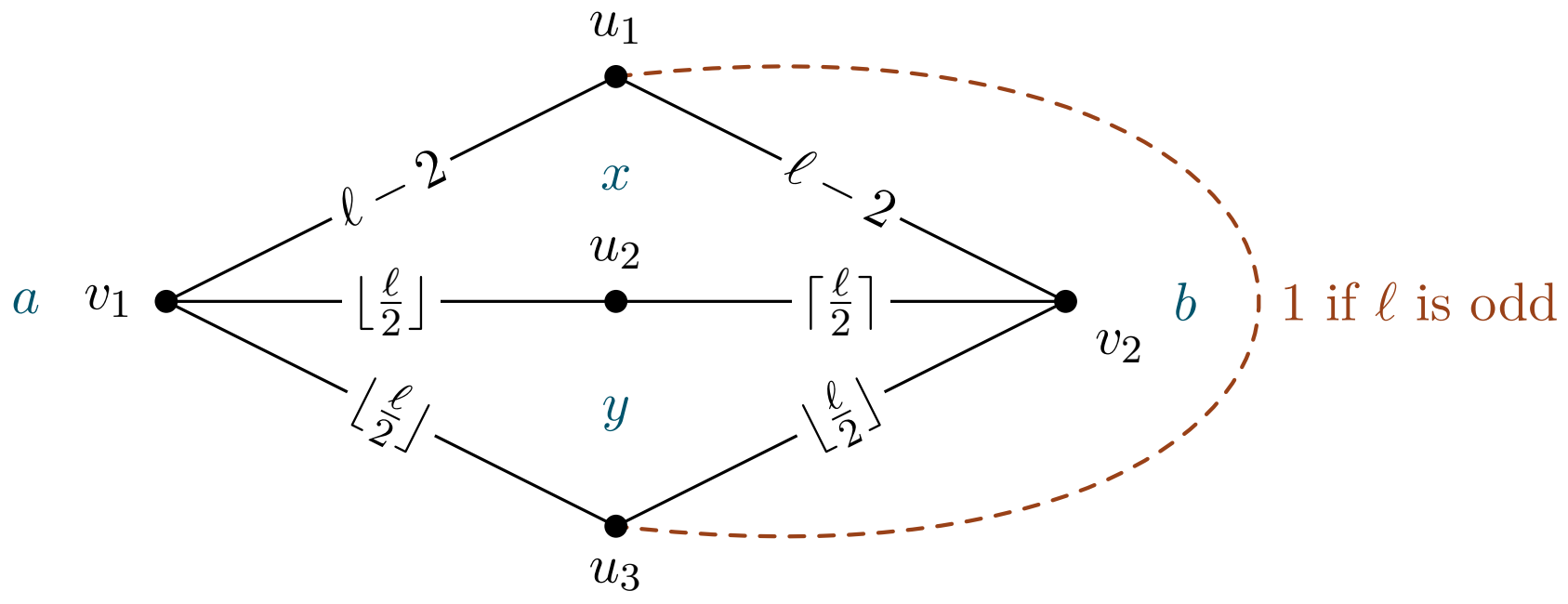

Let \(a,b,x,y\) be the vertices of \(F\) corresponding to the marked
regions in \Cref{dual-example}. A bundle of \(r\) parallel edges gives
a path of length \(r\) between the vertices on its two sides.
For odd \(\ell\), make \(F\) all-positive. For even \(\ell\), give
opposite signs to the two threads joining each pair among \(a,x,y\).

\begin{claim}
The signed graph \(F\) is \(H\)-critical.
\end{claim}

\begin{proof}[Proof of the claim]
\renewcommand{\qedsymbol}{\(\diamond\)}
Each copy of \(H\) must go once around \(H\) under a homomorphism,
since its image is a shortest odd or negative closed walk. By
\Cref{path-extension}, it suffices to rule out an \(H\)-coloring of
\(F\) and to give one after each edge deletion.

\noindent\textbf{Case 1: \(\ell=2k+1\).}
The edge \(ab\) and the two paths of length \(k\) to \(y\) form a
copy of \(H\), as do the two \(x,y\)-paths of lengths \(k,k+1\).
Thus \(a,b\) receive the two colors at distance \(k\) from the color
of \(y\), and \(x\) must receive one of them. Yet the paths from \(x\)
to \(a,b\) have length \(\ell-2\) and require distinct end colors.
Indeed, \(H\) has no closed walk of this length, but any two distinct
colors are joined by an odd arc that we can lengthen by backtracks.

If the \(x,a\)-path is broken, give \(x\) the color of \(a\).
If the \(a,y\)-path is broken, give \(b,x\) the two colors at distance
\(k\) from the color of \(y\) and give \(a\) the neighbor of the color
of \(b\) other than the color of \(x\). Interchanging \(a,b\) covers
two more paths. If \(ab\) is deleted, give \(a,b\) one of the two
colors at distance \(k\) from the color of \(y\) and \(x\) the other.
If an \(x,y\)-path is broken,
the other has length at least two and allows at least three colors at
\(x\) for fixed \(y\), so we can avoid the colors of \(a,b\).

\noindent\textbf{Case 2: \(\ell=2k\).}
Here \(a=b\). The two \(a,y\)-paths and the two \(x,y\)-paths each
form a negative \(2k\)-cycle. Thus both \(a,x\) must receive the color
antipodal to the color of \(y\). But the two \(a,x\)-paths of length
\(2k-2\) have opposite signs. Equal colors would require a negative
closed walk shorter than \(2k\). Conversely, for distinct colors in
the same part of \(H\), the two arcs between them have opposite signs
and even lengths at most \(2k-2\). Adding backtracks therefore colors
both paths for any prescribed switches at their ends.

If an \(a,x\)-path is broken, give \(a,x\) the same antipodal color.
With the switch at \(y\) fixed, reversing the \(x,y\)-cycle changes
whether \(x\) is switched, since the two target arcs have opposite
signs. Choose the direction that lets the surviving path alternate
on one edge.
If a path of length \(k\) to \(y\) is broken, color the intact cycle
and let the surviving \(k\)-path follow a walk from the color of \(y\)
with a backtrack. Its end is not antipodal, so both \(a,x\)-paths extend.
\end{proof}

Counting the edges of \(D\) gives \(e(F)=4\ell-4\), and Euler's formula
gives \(v(F)=4\ell-7\). Thus \(e(F)-v(F)=3\), so \(F\) is not a
subdivision of \(K_4\) and attains the bound.
\end{proof}

The \emph{maximum average degree} of \(G\) is
\(\operatorname{mad}(G)=\max_{J\subseteq G}\frac{2e(J)}{v(J)}\).
Charpentier, Naserasr and Sopena~\cite{CNS} proved that
every signed bipartite graph \(G\) with \(\operatorname{mad}(G)<\frac{18}{7}\)
admits a homomorphism to \(C_{-4}\). The following corollary answers
their question about the sharp bound for longer negative even cycles.

\begin{corollary}\label{average-degree}
Let $\ell$ be an integer with $\ell\geq 4$. Let \(H\) be a positive odd
cycle or a negative even cycle of length \(\ell\).
Let \(G\) be a signed graph satisfying
\(g_{ij}(G)\ge g_{ij}(H)\) for all \(i,j\in\{0,1\}\).
\begin{itemize}\setlength{\itemsep}{1pt}
\item If \(\operatorname{mad}(G)<\frac{6\ell-6}{3\ell-5}\), then
\(G\) admits a homomorphism to \(H\).
\item If \(\operatorname{mad}(G)<\frac{6\ell-8}{3\ell-6}\), then
\(G\) admits a homomorphism to \(H\) if and only if it contains
no member of \(\Ecal_\ell\).
\item If \(\operatorname{mad}(G)<\frac{8\ell-8}{4\ell-7}\), then
\(G\) admits a homomorphism to \(H\) if and only if it contains
no \(H\)-critical subdivision of \(K_4\).
\end{itemize}
All three thresholds are sharp, even for planar graphs. The last two
coincide for \(\ell=4\).
\end{corollary}

\begin{proof}
The girth condition is hereditary, so \(G\not\to H\) precisely when
\(G\) contains an \(H\)-critical subgraph \(G'\). Since
\(\operatorname{mad}(G)\ge\frac{2e(G')}{v(G')}\),
\Cref{minimum-density,outside-k4} give the first and third assertions. For the second,
if \(G'\notin\Ecal_\ell\), then \(\rho(G')\le-4\) by
\Cref{minimum-density} and integrality. Since \(e(G')-v(G')\ge2\),
\[
 v(G')\le(\ell-1)(e(G')-v(G'))+\ell-4
       \le\frac{3\ell-6}{2}(e(G')-v(G')).
\]
Thus \(e(G')\ge\frac{3\ell-4}{3\ell-6}v(G')\).

For sharpness in the first and third assertions, take a member of
\(\Ecal_\ell\) and the dual of the graph in \Cref{dual-example}, respectively.
For the second,
subdivide \(K_4\) so that \(ab,ac,bc,ax,bx,cx\) have lengths
\(\ell-3,\ell-3,\ell-2,2,1,1\), respectively, giving each path the
sign of \(H\). The triangles have lengths
\(\ell,\ell,\ell,3\ell-8\) and the quadrilaterals
\(2\ell-2,2\ell-2,2\ell-4\). By \Cref{subdivisions} this gives
a critical graph with \(3\ell-6\) vertices and \(3\ell-4\) edges.
It has one fewer edge than a member of \(\Ecal_\ell\).
Both this example and the example for the third assertion are
critical, so neither contains a proper \(H\)-critical subgraph.

For each example \(G\), \Cref{local-rank} gives
\(p_\ell(J)>p_\ell(G)\ge0\) for every proper subgraph \(J\) with
at least one vertex. Thus \(\frac{p_\ell(J)}{v(J)}>\frac{p_\ell(G)}{v(G)}\),
or \(\frac{e(J)}{v(J)}<\frac{e(G)}{v(G)}\). Hence
\(\operatorname{mad}(G)=\frac{2e(G)}{v(G)}\), proving sharpness.
\end{proof}

\subsection{A cycle of links for composite target lengths}

A \emph{series-parallel graph} is built from single edges with ordered
terminals by composing disjoint graphs without changing edge signs.
Series composition identifies the second terminal of one graph with the
first of the other and keeps the outer terminals; parallel composition
identifies corresponding terminals.

Let $h$ be an odd integer with $h\geq 3$. Obtain \(G\) by replacing each edge of
\(C_h\) by a \emph{link}:
two internally disjoint paths between its ends, each of length at
least two, with total length \(\ell\). Each link adds \(\ell-2\) vertices
and contributes \(\ell\) edges. Thus \(v(G)=(\ell-1)h\) and \(e(G)=\ell h\),
as in \Cref{asymptotic-density}. The graph is simple, planar and
series-parallel: each link is in parallel with the chain of the others.

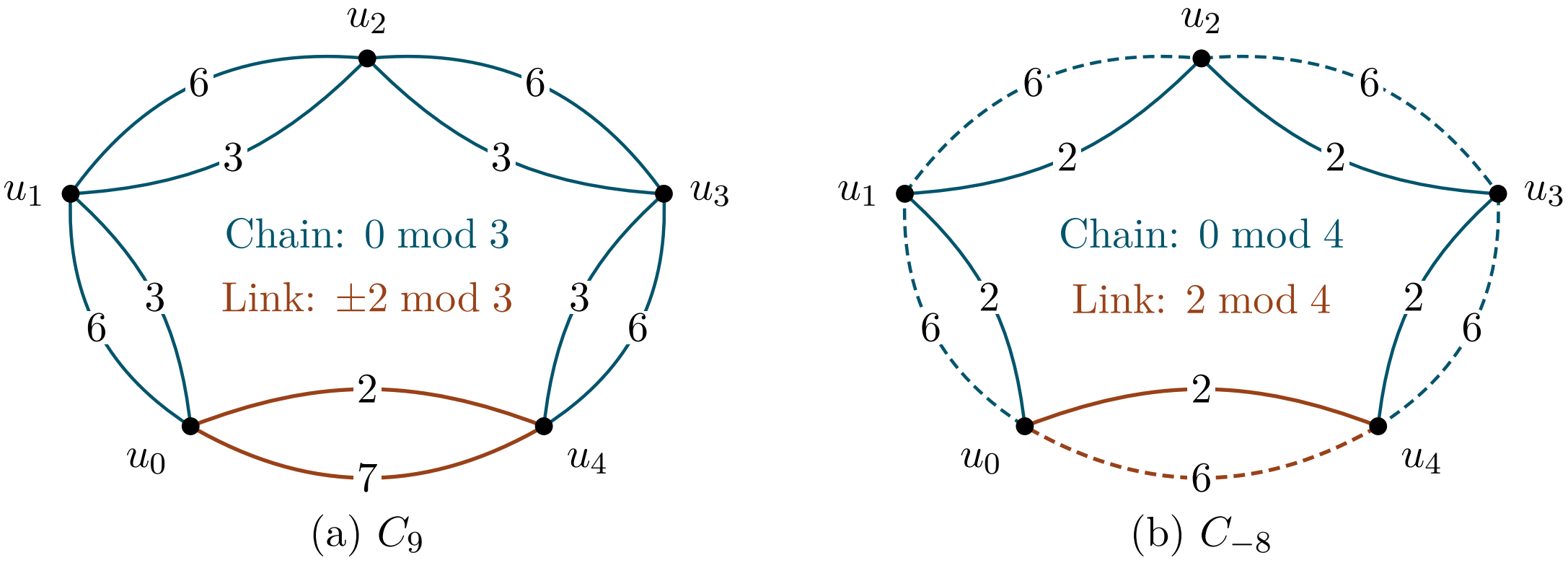
\begin{figure}[!ht]
\centering
\begin{tikzpicture}[font=\small,
  joint/.style={circle,fill=black,inner sep=1.65pt},
  chain/.style={draw=markededge,line width=.85pt},
  closing/.style={draw=inputpath,line width=1pt},
  neg/.style={dash pattern=on 3pt off 1.65pt},
  len/.style={midway,fill=white,inner sep=.85pt,text=black}]
  \foreach \panel/\shift in {0/0,1/7.65}{
    \begin{scope}[xshift=\shift cm]
      \coordinate (u0) at (-1.62,-1.45);
      \coordinate (u1) at (-2.72,.68);
      \coordinate (u2) at (0,1.92);
      \coordinate (u3) at (2.72,.68);
      \coordinate (u4) at (1.62,-1.45);
      \foreach \i/\j in {0/1,1/2,2/3,3/4,4/0}{
        \ifnum\i=4
          \tikzset{link/.style={closing}}
          \def\outerlen{7}\def\innerlen{2}
        \else
          \tikzset{link/.style={chain}}
          \def\outerlen{6}\def\innerlen{3}
        \fi
        \ifnum\panel=0
          \draw[link] (u\i) to[bend left=30] node[len] {\(\outerlen\)} (u\j);
          \draw[link] (u\i) to[bend right=21] node[len] {\(\innerlen\)} (u\j);
        \else
          \draw[link,neg] (u\i) to[bend left=30] node[len] {\(6\)} (u\j);
          \draw[link] (u\i) to[bend right=21] node[len] {\(2\)} (u\j);
        \fi
      }
      \foreach \i/\side in {0/below left,1/left,2/above,3/right,4/below right}
        \node[joint,label={\side:\(u_{\i}\)}] at (u\i) {};
      \ifnum\panel=0
        \node[markededge] at (0,.32) {Chain: \(0\bmod 3\)};
        \node[inputpath] at (0,-.28) {Link: \(\pm2\bmod 3\)};
        \node at (0,-2.45) {(a) \(C_9\)};
      \else
        \node[markededge] at (0,.32) {Chain: \(0\bmod 4\)};
        \node[inputpath] at (0,-.28) {Link: \(2\bmod 4\)};
        \node at (0,-2.45) {(b) \(C_{-8}\)};
      \fi
    \end{scope}
  }
\end{tikzpicture}
\caption{The chain and the closing link impose incompatible differences
between \(u_0\) and \(u_4\). Numbers give path lengths. Solid paths
are positive and dashed paths are negative.}
\label{odd-links}
\end{figure}

\begin{proof}[Proof of \Cref{asymptotic-density}]
Each link below is a copy of \(H\) up to switching, so any homomorphism
to \(H\) takes it once around \(H\). Either direction is possible
for any starting label of the prescribed parity. After deleting an
edge, we need only color the intact links and the surviving path.

\noindent\textbf{Case 1: \(H=C_{-2k}\).}
Use a positive path of length \(2\) and a negative path of length
\(\ell-2\) in each link. For \(\ell=4\) this is the construction
of Naserasr, Pham and Wang~\cite{NPW} for odd cycles.
Each positive path follows two consecutive edges of \(H\), so its
end labels differ by \(\pm2\) modulo \(4k\). The labels on \(C_h\)
would therefore alternate between two classes modulo \(4\), impossible
since \(h\) is odd (see \Cref{odd-links}(b)).

After an edge deletion, pair the \(h-1\) intact links and map the
two links in each pair around \(H\) in opposite directions.
The chain then has equal end labels, so the positive path can
follow a backtrack. If the negative path survives instead, use the
same direction for one pair. The positive paths now advance four
edges in total. Complete one turn with the remaining \(\ell-4\) edges
and one backtrack. The resulting closed walk is negative, as required.

\noindent\textbf{Case 2: \(H=C_{2k+1}\).}
Make all edges positive. Choose a divisor \(d\) of \(\ell\) with
\(3\le d\le\frac{\ell}{3}\). Use \(h-1\) links of path lengths
\(d,\ell-d\) and a closing link of path lengths \(2,\ell-2\).
Along the chain, consecutive end colors differ by \(\pm d\) modulo
\(\ell\), so the two ends have the same color modulo \(d\).
The closing link requires a difference of \(\pm2\), a contradiction.
For example, in \Cref{odd-links}(a) the chain allows differences
\(0,3,6\) modulo \(9\), but the closing link allows only \(2,7\).

If we delete an edge of the closing link, the same pairing as in
Case~1 gives end colors differing by \(0\) or \(2d\).
These extend over the path of length \(2\) or \(\ell-2\), respectively:
use one backtrack, or follow the arc of length \(\ell-2d\) and
add \(d-1\) backtracks.
If we delete an edge of the chain, pair all but one of its intact
links in opposite directions. Depending on the direction of the
closing link relative to the unpaired link, the end colors of the
broken link are joined by an arc of length \(d-2\) or \(\ell-d-2\).
Adding one backtrack gives a walk of length \(d\) or \(\ell-d\),
respectively, for the surviving path.

Thus \(G\) admits no homomorphism to \(H\), but \(G-e\) does for every
edge \(e\). Since \(G\) is not a cycle and has no isolated vertices,
it is \(H\)-critical by \Cref{path-extension}.
\end{proof}

\subsection{Prime lengths and series-parallel graphs}\label{series-parallel}

\begin{proof}[Proof of \Cref{prime-networks}]
Fix a series-parallel decomposition of \(G\). For each piece \(H\) with
terminals \(u,v\), let \(D(H)\) be the set of differences
\(f(v)-f(u)\) over all \(C_{2k+1}\)-colorings \(f\) of \(H\), taken modulo
\(\ell\). By criticality, only \(D(G)\) is empty.
No piece has \(D(H)=\Z_\ell\). Otherwise, color \(G-e\) for some
\(e\in E(H)\). Choose a coloring of \(H\) with the same terminal
difference and translate it to agree at both terminals. Only \(u,v\)
can meet edges outside \(H\), so this would color \(G\).
We prove by induction that
\begin{equation}\label{eq:terminal-growth}
 e(H)\geq\frac{\ell-1}{\ell-2}v(H)-1-\frac{|D(H)|}{\ell-2}.
\end{equation}
Equality holds for an edge. If \(H\) is the series or parallel
composition of \(H_1,H_2\), then \(e(H)=e(H_1)+e(H_2)\).
When two graphs are joined in series, their sets of possible color
differences between the ends add. Indeed, we can translate the colors
of \(H_2\) to agree with those of \(H_1\) at the shared vertex.
Thus \(D(H)=D(H_1)+D(H_2)\) and \(v(H)=v(H_1)+v(H_2)-1\).
Since \(D(H)\ne\Z_\ell\), Cauchy--Davenport~\cite{Davenport} gives
\(|D(H_1)|+|D(H_2)|\le |D(H)|+1\). In parallel,
\(v(H)=v(H_1)+v(H_2)-2\) and \(D(H)=D(H_1)\cap D(H_2)\), so
\(|D(H_1)|+|D(H_2)|\le |D(H)|+\ell\).
Adding the inductive bounds gives \eqref{eq:terminal-growth}.
Since \(D(G)=\varnothing\), this proves the bound in \Cref{prime-networks}.

For sharpness, put a chain of \(\ell-3\) links of lengths \(2,\ell-2\)
in parallel with a path of length two, obtaining \(F\).
Join two colors in a graph \(J\) if they are at distance two in
\(C_\ell\). Since \(\ell\) is odd, moving two edges at a time visits
every color, so \(J\) is again an \(\ell\)-cycle.
Each link must go once around \(C_\ell\), so its ends can receive
exactly the adjacent pairs in \(J\). Thus the chain gives a walk
of length \(\ell-3\) in \(J\). The extra path permits equal or
adjacent colors in \(J\). Adjacency would close an odd walk of
length \(\ell-2\) in \(J\), which is impossible. Equal colors are
possible by alternating along one edge of \(J\).

Deleting any edge of \(F\) allows distinct colors at its terminals.
Indeed, regard \(F\) as a cyclic sequence of links and one extra
path. If a link or the extra path loses an edge, color the other
\(\ell-3\) pieces along an even walk in \(J\). If a short path
survives in a broken link, alternate along one edge of \(J\) to give
that link equal end colors. Otherwise take two consecutive edges of
\(J\) and add backtracks to give the broken piece distinct end colors.
These extend over any surviving long path by the odd arc in \(C_\ell\)
and backtracks. In either case the terminals of \(F\) receive distinct
colors: the extra path follows an edge of \(J\) or is itself broken.

For each positive integer \(t\), form \(G\) by joining \(t\) copies of
\(F\) in series and adding a path of length \(\ell-2\) between the
outer terminals. The chain forces equal
colors there, whereas the added path requires distinct colors.
Deleting an edge of the path allows equal colors. Deleting an edge
in a copy allows distinct colors there, and each intact copy can
repeat its initial color at its other end. Thus the added path
extends. By \Cref{path-extension}, the graph is \(C_\ell\)-critical.
Each copy has \((\ell-1)(\ell-2)\) edges and
\((\ell-2)^2+1\) vertices, giving \(t(\ell-1)(\ell-2)+\ell-2\) edges
and \(t(\ell-2)^2+\ell-2\) vertices overall. Hence
\(e(G)=\frac{\ell-1}{\ell-2}v(G)-1\) for every \(t\ge1\), proving
sharpness in \Cref{prime-networks}.
\end{proof}

\subsection{Ore graphs and the question of Postle and Smith-Roberge}\label{odd-density}

An \(r\)-Ore graph is built from copies of \(K_r\) by Ore
compositions~\cite{KYgeneral,PSR}: delete an edge \(uv\) of one
graph, split a vertex of the other into two nonadjacent vertices of
positive degree and identify them with \(u,v\).

Let $k$ be an integer with $k\geq 2$. Set \(\ell=2k+1\).
Replace each edge of an ordinary graph \(F\)
by an all-positive path of length \(\ell-2\) to obtain \(G\).
Two colors of \(C_\ell\) are joined by a walk of length \(\ell-2\)
exactly when they are distinct: take the odd arc between them and
add backtracks. Thus \(G\to C_\ell\) if and only if \(F\to K_\ell\).
If \(e\) lies on the path replacing \(xy\), then \(G-e\to C_\ell\)
if and only if \(F-xy\to K_\ell\), since both remaining segments
extend freely. Isolated vertices are unchanged and
\(g(G)\ge3(\ell-2)\ge\ell\). Hence \(G\) is \(C_\ell\)-critical
exactly when \(F\) is \((\ell+1)\)-critical, that is, \(\chi(F)=\ell+1\)
and every proper subgraph is \(\ell\)-colorable~\cite{NPW,PSR}.

Substituting \(v(G)=v(F)+(\ell-3)e(F)\) and \(e(G)=(\ell-2)e(F)\)
in \eqref{eq:ore} gives the Kostochka--Yancey bound~\cite{KYgeneral}
\(e(F)\geq\frac{(\ell+2)(\ell-1)}{2\ell}v(F)
-\frac{(\ell+1)(\ell-2)}{2\ell}\).
Equality holds for \((\ell+1)\)-Ore graphs with arbitrarily many
vertices~\cite{PSR}. Their subdivisions are nonplanar
since \(\chi(F)=2k+2\ge6\), with limiting density
\(\frac{\ell}{\ell-1}+\frac{2}{(\ell-1)(\ell^2-3)}\).

For odd composite \(\ell=2k+1\), the graphs in \Cref{asymptotic-density}
have \(v(G)=(\ell-1)h\) and \(e(G)=\ell h\). Substituting these values
in \eqref{eq:ore} shows that the bound fails exactly when \(h>(k+1)(2k-1)\).

For prime \(2k+1\ge5\) and unrestricted \(C_{2k+1}\)-critical graphs,
the bound in \Cref{minimum-density} and the subdivided Ore graphs give
\begin{equation}\label{eq:slope}
   \frac{2k+1}{2k}
       \le\liminf_{v(G)\to\infty}\frac{e(G)}{v(G)}
       \le\frac{k(2k+3)}{2k^2+2k-1}.
\end{equation}
The bounds in \eqref{eq:slope} differ by
\(\frac{1}{2k(2k^2+2k-1)}\). For \(C_5\) they are \(\frac{5}{4}\)
and \(\frac{14}{11}\), respectively.

\begin{corollary}\label{ore-range}
Let \(k\) be an integer with \(k\ge2\).
Every \(C_{2k+1}\)-critical graph \(G\) with
\(e(G)-v(G)\le2k+2\) satisfies
\[
 e(G)\geq\frac{k(2k+3)}{2k^2+2k-1}v(G)
          -\frac{(k+1)(2k-1)}{2k^2+2k-1}.
\]
\end{corollary}

\begin{proof}
By \eqref{eq:rho}, this inequality is equivalent to
\(\rho(G)+2\le-\frac{e(G)-v(G)}{k+1}\).
For \(G\in\Ecal_{2k+1}\), this reduces to
\(-1\le-\frac{2}{k+1}\). Otherwise \Cref{minimum-density}
and integrality give \(\rho(G)\le-4\), and the claim follows from
\(e(G)-v(G)\le2k+2\).
\end{proof}

\section{Planar applications and sharpness}\label{planar-remarks}

\subsection{Euler's formula and folding}\label{folding}

Let \(H\) be a positive odd cycle or a negative even cycle of length
\(\ell\). For an \(H\)-critical signed plane graph \(G\), the first bound
in \Cref{minimum-density} also follows from Jafari's partition
criterion~\cite[v3]{Jafari}.
In \(D=G^*\), prescribe the outdegree
\(d^+(i)\equiv\frac{d_D(i)+\ell\eta(C_i)}{2}\pmod\ell\) at each vertex \(i\).
The numerator is even since \(d_D(i)=|C_i|\equiv\ell\eta(C_i)\pmod2\).
The prescription is \emph{compatible}: the prescribed outdegrees sum
to \(e(D)\) modulo \(\ell\), since \(\sum_i\eta(C_i)\) is even.
By the duality preceding \Cref{face-windings}, an orientation with
these outdegrees would give an \(H\)-coloring of \(G\).

Suppose some induced subgraph \(D[X]\) contains an edge \(e\) and admits an orientation
for every compatible prescription modulo \(\ell\). Deleting the primal
edge dual to \(e\) gives an \(H\)-colorable graph with dual \(D/e\).
The faces outside \(X\) are unchanged. Keep the resulting orientation
on all edges outside \(D[X]\). At each vertex of \(X\), subtract the
number of outgoing edges already oriented from its prescribed outdegree.
The remaining prescriptions sum to \(e(D[X])\) modulo \(\ell\), so we
could orient \(D[X]\) and complete the orientation of \(D\), a
contradiction. In particular, no two vertices are joined by \(\ell-1\)
or more parallel edges, since these could realize any outdegree
modulo \(\ell\) at one end and hence both compatible outdegrees.

Choose a smallest vertex set \(X\) with \(|X|\ge3\) spanning at least
\(\ell(|X|-1)-2\) edges, if one exists. Each proper subset \(Y\)
of size at least two spans at most \(\ell(|Y|-1)-2\) edges by
minimality and the multiplicity bound. In a partition of \(X\) into
\(r\ge2\) parts, at most \(\ell(|X|-r)\) edges lie within the parts.
Thus at least \(\ell(r-1)-2\) edges join distinct parts.
For \(r=2\), at least one part has two or more vertices, so we can
subtract two more from the upper bound on internal edges. Hence every
cut has size at least \(\ell\). Jafari's criterion requires only
\(\ell-1\) for cuts and \(\ell(r-1)-2\) for partitions. It therefore
gives every compatible prescription on \(D[X]\), a contradiction.
Thus \(e(G)=e(D)\le\ell(v(D)-1)-3\). Substituting
\(v(D)=e(G)-v(G)+2\ge4\) by Euler's formula and \Cref{thread-properties} gives
\(e(G)\geq\frac{\ell}{\ell-1}v(G)-\frac{\ell-3}{\ell-1}\).
Members of \(\Ecal_\ell\) attain both bounds in \Cref{minimum-density}.

By \(2\)-connectivity (\Cref{paths}), all facial walks are
cycles. If each has length at least \(g\ge3\), Euler's formula gives
\(g(e(G)-v(G)+2)\le2e(G)\), or
\begin{equation}\label{eq:euler}
                    e(G)\leq\frac{g}{g-2}v(G)-\frac{2g}{g-2}.
\end{equation}
At \(g=2\ell\), \eqref{eq:euler} gives
\((\ell-1)e(G)\leq\ell v(G)-2\ell\), whereas the bound in
\Cref{minimum-density} gives
\((\ell-1)e(G)\geq\ell v(G)-(\ell-3)\).

\begin{proof}[Proof of \Cref{planar-girth} and the first part of \Cref{planar-negative-girth}]
For either target \(H\), choose a plane counterexample \(G\) minimizing
\(v(G)\), then \(e(G)\). Thus \(G\) is \(H\)-critical.
For \(H=C_{2k+1}\), the folding lemma of Klostermeyer and
Zhang~\cite{KZ} forces each face to have length \(g_o(G)\).
For \(H=C_{-2k}\), the signed folding lemma of Naserasr, Rollov\'a and
Sopena~\cite{NRSfold} forces each face to be negative and
have length \(g_-(G)\).
Every face has length at least \(4k+3=2\ell+1\) for \(C_{2k+1}\)
and at least \(4k=2\ell\) for \(C_{-2k}\).
In either case, \eqref{eq:euler} contradicts the bound in \Cref{minimum-density}.
\end{proof}

\subsection{The sharp threshold for negative even cycles}

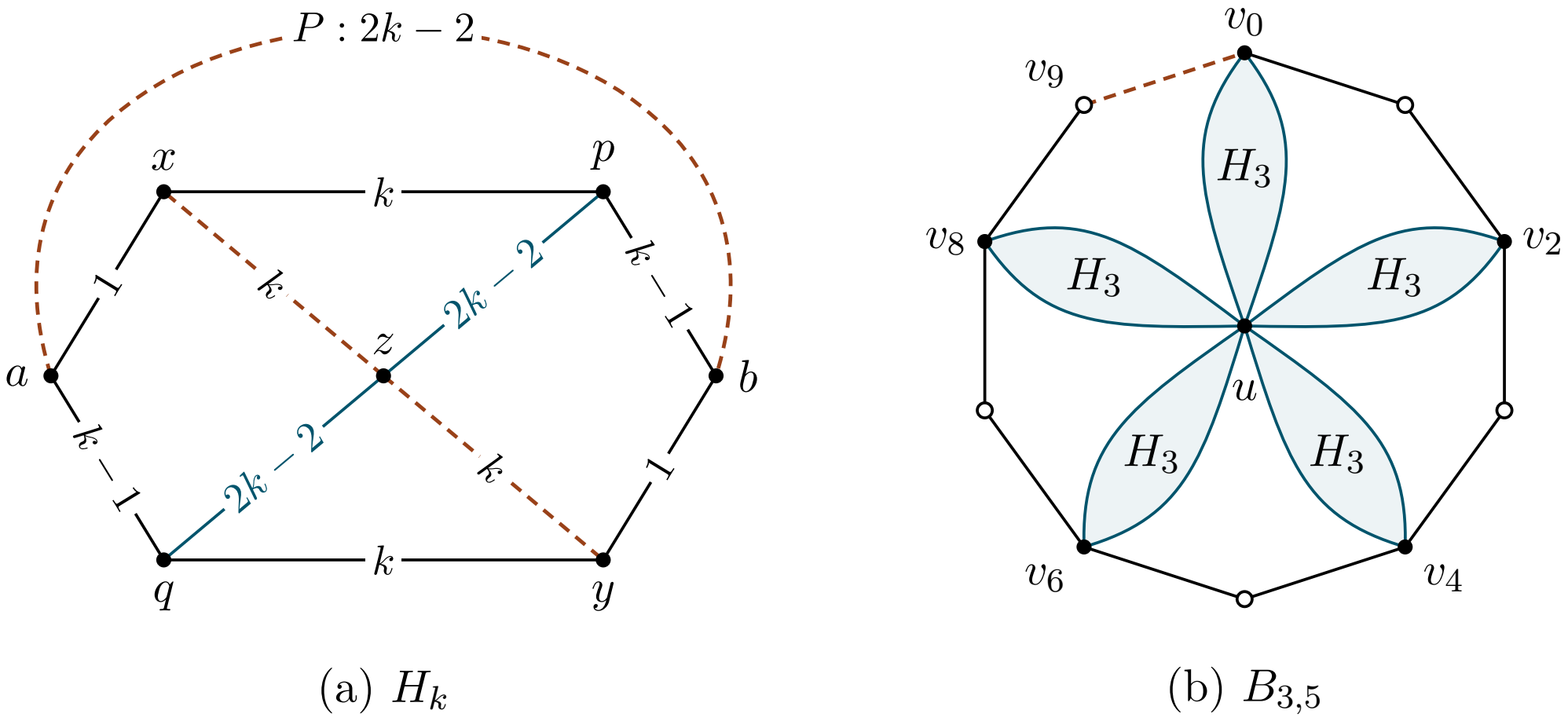
\begin{figure}[!ht]
\centering
\begin{tikzpicture}[font=\small, line width=.7pt,
  neg/.style={draw=inputpath,dash pattern=on 3pt off 2pt,line width=.9pt},
  len/.style={sloped,midway,fill=white,inner sep=1.5pt,font=\footnotesize}]
  \coordinate (a) at (-2.8,0);
  \coordinate (x) at (-1.85,1.55);
  \coordinate (p) at (1.85,1.55);
  \coordinate (b) at (2.8,0);
  \coordinate (y) at (1.85,-1.55);
  \coordinate (q) at (-1.85,-1.55);
  \coordinate (z) at (0,0);
  \draw (a) -- node[len] {\(1\)} (x) -- node[len] {\(k\)} (p)
        -- node[len] {\(k-1\)} (b) -- node[len] {\(1\)} (y)
        -- node[len] {\(k\)} (q) -- node[len] {\(k-1\)} cycle;
  \draw[neg] (a) .. controls (-4,3.9) and (4,3.9) ..
    node[len] {\(P:2k-2\)} (b);
  \foreach \v in {x,y}
    \draw[neg] (z) -- node[len] {\(k\)} (\v);
  \foreach \v in {p,q}
    \draw[markededge] (z) -- node[len] {\(2k-2\)} (\v);
  \foreach \v/\where in {a/left,b/right,x/above,p/above,y/below,q/below,z/above}
    \fill (\v) circle (1.8pt) node[\where=1pt] {\(\v\)};
  \node at (0,-2.65) {(a) \(H_k\)};
  \begin{scope}[shift={(7.25,.42)}]
    \foreach \i in {0,...,9}
      \coordinate (v\i) at ({90-36*\i}:2.3);
    \draw (v0) -- (v1) -- (v2) -- (v3) -- (v4) -- (v5) --
          (v6) -- (v7) -- (v8) -- (v9);
    \draw[neg] (v9) -- (v0);
    \foreach \i in {0,2,4,6,8}{
      \begin{scope}[rotate={90-36*\i}]
        \draw[fill=markededge!7,draw=markededge]
          (0,0) .. controls (1.13,.39) and (1.6,.54) .. (2.3,0)
          .. controls (1.6,-.54) and (1.13,-.39) .. cycle;
      \end{scope}
      \node at ({90-36*\i}:1.33) {\(H_3\)};
    }
    \foreach \i in {1,3,5,7,9}
      \draw[fill=white] (v\i) circle (1.8pt);
    \foreach \i/\where in {0/above,2/right,4/below right,6/below left,8/left}
      \fill (v\i) circle (1.8pt) node[\where] {\(v_{\i}\)};
    \node[above left] at (v9) {\(v_9\)};
    \fill (0,0) circle (1.8pt);
    \node at (0,-.54) {\(u\)};
  \end{scope}
  \node at (7.25,-2.65) {(b) \(B_{3,5}\)};
\end{tikzpicture}
\caption{The construction in \Cref{planar-negative-girth}.
In (a), numbers give path lengths. Dashed paths are negative and
solid paths are positive. In (b), the five shaded regions are copies
of \(H_3\) with \(a=u\) and \(b=v_{2i}\) for \(0\le i<5\).
The only negative edge on the rim is \(v_9v_0\).}
\label{signed-wheel}
\end{figure}

Let $k$ be an integer with $k\geq 2$. We construct the signed plane graph
\(H_k\) in \Cref{signed-wheel}(a) with two distinguished vertices \(a,b\)
that receive distinct colors in every \(C_{-2k}\)-coloring.
On the all-positive cycle \(C=c_0c_1\cdots c_{4k-1}c_0\), mark
\(a=c_0,x,p,b,y,q\) in order with arc lengths \(1,k,k-1,1,k,k-1\).
Inside \(C\), join a new vertex \(z\) to \(x,y\) by negative paths
of length \(k\) and to \(p,q\) by positive paths of length \(2k-2\).
Outside, add a negative \(a,b\)-path \(P\) of length \(2k-2\).
All internal vertices are new and distinct. Make one edge per
negative path negative and all others positive. We denote paths
and arcs by their ends.

The graph \(H_k\) is simple and bipartite: give \(c_i\) the parity
of \(i\) and \(z\) that of \(k+1\). A cycle avoiding \(P\) is \(C\)
or uses two paths from \(z\) and an arc of \(C\). Its length is at
least \(k+(2k-2)+k=4k-2\) for consecutive ends among \(x,p,y,q\)
and at least \(4k\) for opposite ends. Every other \(a,b\)-path
has length at least \(2k\), following half of \(C\) or using two
paths from \(z\). Thus \(g(H_k)=g_-(H_k)=4k-2\), attained by \(P\)
and either half of \(C\).

As in \Cref{paths}, we represent a \(C_{-2k}\)-coloring \(f\) by
labels in \(\Z_{4k}\). View these labels as vertices of \(C_{4k}\) in cyclic
order. For labels of the prescribed parities, a positive path of
length \(r\) can follow any walk of length \(r\) between them.
Thus it suffices that their distance be at most \(r\). For a negative
path we use the antipode of the second label instead, by
\eqref{eq:string}. In particular, a negative path of length \(2k-2\)
forbids only equal labels.

\begin{lemma}\label{signed-terminals}
Fix \(f(a)=0\). An even label \(f(b)\in\Z_{4k}\) extends to a labeling
of \(H_k\) satisfying \eqref{eq:edge-labels} if and only if \(f(b)\notin\{0,2k\}\).
After deleting any edge of \(P\), the label \(f(b)=0\) extends.
After deleting any other edge, the label \(f(b)=2k\) extends.
\end{lemma}

\begin{proof}
Switch at \(z\). By \eqref{eq:edge-labels}, this adds \(2k\) to
\(f(z)\) alone, leaving the labels at \(a,b\) unchanged.
Now \(zx,zy\) are positive paths of length \(k\), while \(zp,zq,P\)
are negative paths of length \(2k-2\). Thus \(P\) excludes \(f(b)=0\).

Suppose \(f(b)=2k\). Each half of \(C\) must follow a shortest arc
from \(0\) to \(2k\) in \(C_{4k}\). If the halves follow different
arcs, the labels of \(x,y\) are antipodal. The only labels within
distance \(k\) of both are the two midpoints, the labels of \(p,q\).
If the halves follow the same arc, we may take it to be
\(0,1,\ldots,2k\). Then \(x,y\) have labels \(1,2k-1\). The only
labels of the required parity within distance \(k\) of both are
\(k-1,k+1\), again the labels of \(q,p\). In either case \(z\) must
share a label with \(p\) or \(q\), contrary to \(zp\) or \(zq\).

By reflection it remains to consider even labels \(f(b)=t\) with
\(2\le t\le2k-2\). Set \(f(x)=1\), \(f(y)=t+1\),
\(f(p)=f(q)=k-1\) and \(f(z)=k+1\). On the arc \(1,\ldots,2k-1\),
each label is within distance \(k\) of both \(k-1\) and \(k+1\).
Also \(0,t\) are within distance \(k-1\) of \(k-1\). Hence all
positive paths extend, and each negative path has distinct end labels.
The same choice works for \(t=0\) if an edge of \(P\) is deleted.

For any other deletion, fold the two halves of \(C\) onto the same
arc \(0,\ldots,2k\) as above and set \(f(z)=k+1\). Only \(zp\) fails.
By a half-turn of \(C\) and adding \(2k\) to all labels if necessary,
we may assume that the broken path is \(zp,xp,pb,zx\) or \(ax\).
Keep these labels for \(zp\). For \(xp\) or \(pb\), change the label
of \(p\) to \(k+3\) or \(k-1\), respectively. For \(zx\) or \(ax\),
change the label of \(z\) to \(k+3\); for \(ax\) also change the
label of \(x\) to \(3\). Each intact negative path now has distinct
end labels. All intact positive paths extend: in particular, the
distances from \(k+3\) to \(2k\) and to \(2k-1\) are at most \(k-1\) and \(k\), respectively, even for \(k=2\). The two segments of the broken path extend from their ends.
\end{proof}

\begin{proof}[Proof of \Cref{planar-negative-girth}]
Let $t$ be an integer with $t\geq 2k-1$. Draw a cycle
\(R=v_0v_1\cdots v_{2t-1}v_0\) with one negative edge and place \(u\) inside it. For \(0\le i<t\), attach a copy of \(H_k\) at \(a=u\), \(b=v_{2i}\). Call the result \(B_{k,t}\) and set \(B_k=B_{k,2k-1}\).
Since \(a,b\) are cofacial, the copies embed inside \(R\) meeting only at \(u\). The graph is bipartite with \(u\) and all \(v_{2i}\) in the same part.

Any cycle other than \(R\) or a cycle in one copy uses a rim arc and an \(a,b\)-path in each of two copies, hence has length at least
\(2(2k-2)+2=4k-2\). Since \(2t\ge4k-2\) and each copy contains a
negative cycle of length \(4k-2\), \(g(B_{k,t})=g_-(B_{k,t})=4k-2\).
Counting paths gives \(v(H_k)=12k-10\) and \(e(H_k)=12k-6\).
Thus \(v(B_{k,t})=2t+1+t(12k-12)=(12k-10)t+1\) and
\(e(B_{k,t})=2t+t(12k-6)=(12k-4)t\).

Suppose \(B_{k,t}\) admits a \(C_{-2k}\)-coloring \(f\). Without loss of
generality, let \(f(u)=0\). By \Cref{signed-terminals}, no \(v_{2i}\)
has color \(0\), and neither does any \(v_{2i+1}\) by parity.
Thus the negative cycle \(R\) would admit a homomorphism to the path
\(C_{-2k}-\{0\}\), a contradiction.

To prove the criticality, it suffices to color \(B_{k,t}-e\) for each edge
\(e\), since \(B_{k,t}\) has no isolated vertices. We construct a
coloring \(f\) of \(B_{k,t}-e\) with \(f(u)=0\).
If \(e\in E(R)\), switch the path \(R-e\) to be positive and color it
alternately with \(2\) and \(1\),
giving color \(2\) to each \(v_{2i}\).
Otherwise, \(e\) lies in the copy of \(H_k\) at some \(v_{2i}\).
By \Cref{signed-terminals}, color this copy minus \(e\) with
\(f(v_{2i})\in\{0,2k\}\). Starting at color \(0\), traverse \(C_{-2k}\)
once with \(t-k\) backtracks between \(1\) and \(2\). This negative
closed walk of length \(2t\) has the sign of \(R\), so it colors \(R\)
from the prescribed label at \(v_{2i}\) and uses color \(0\) nowhere
else. Each intact copy now has a nonzero even color at its rim
vertex. By \Cref{signed-terminals}, either label for this color extends.
\end{proof}

In particular, \(B_2=B_{2,3}\) is a planar \(C_{-4}\)-critical signed
bipartite graph of girth \(6\) with \(43\) vertices, improving on the
\(150\)-vertex example of Naserasr, Pham and Wang~\cite{NPW}.

\subsection{Strongly \texorpdfstring{\(\Z_{2k}\)}{Z(2k)}-connected planar multigraphs}

A loopless multigraph is \emph{strongly \(\Z_{2k}\)-connected}
if it realizes every compatible outdegree prescription modulo \(2k\)
by an orientation~\cite{LSWW}. Li, Shi, Wang and
Wei~\cite{LSWW} asked whether \((4k-2)\)-edge-connectivity
suffices in the plane for \(k\ge3\).

\begin{corollary}\label{strong-orientations}
Let $k$ be an integer with $k\geq 2$.
There are infinitely many Eulerian planar multigraphs of
edge-connectivity \(4k-2\) that are not strongly \(\Z_{2k}\)-connected.
\end{corollary}

\begin{proof}
The dual \(D=B_{k,t}^*\) is loopless and Eulerian since \(B_{k,t}\)
is bridgeless and bipartite. Its bonds correspond to cycles of \(B_{k,t}\),
so its edge-connectivity is \(4k-2\). By Euler's formula, \(v(D)=6t+1\).
The outdegree prescription
\(d^+(i)\equiv\frac{d_D(i)}{2}+k\eta(C_i)\pmod{2k}\) is compatible
by \Cref{folding}. By the duality preceding \Cref{face-windings},
an orientation satisfying it would give a
\(C_{-2k}\)-coloring of \(B_{k,t}\), a contradiction.
\end{proof}

\section{Remarks and further questions}\label{further-questions}

\begin{question}\label{planar-density}
Let $k$ be an integer with $k\geq 2$. If \(2k+1\) is prime,
does every planar \(C_{2k+1}\)-critical graph
\(G\) satisfy
\begin{equation}\label{eq:planar}
 e(G)\geq\frac{4k+1}{4k-1}v(G)-\frac{4k-2}{4k-1}?
\end{equation}
\end{question}

Every \(G\in\Ecal_{2k+1}\) attains equality in \eqref{eq:planar},
since \(v(G)=6k-2\) and \(e(G)=6k\). For composite \(2k+1\), the graphs in
\Cref{asymptotic-density} have \(v(G)=2kh\) and \(e(G)=(2k+1)h\),
so they violate \eqref{eq:planar} when \(h>4k-2\).
For prime \(2k+1\), an affirmative answer would guarantee
a homomorphism to \(C_{2k+1}\) for every planar graph of odd girth at
least \(4k+1\): after folding, \eqref{eq:euler} with \(g=4k+1\) has
the slope of \eqref{eq:planar} but a smaller constant term.

For connected \(G\) and \(\ell=2k+1\), the bounds \eqref{eq:ore},
\eqref{eq:planar} and \(e(G)\geq\frac{\ell-1}{\ell-2}v(G)-1\)
from \Cref{prime-networks} are respectively equivalent to
\[
 \rho(G)+2\le-\frac{e(G)-v(G)}{k+1},\qquad
 \rho(G)+2\le-\frac{e(G)-v(G)}{2},\qquad
 \rho(G)+2\le v(G)-e(G).
\]
Since \(e(G)>v(G)\) for critical graphs, \Cref{prime-networks}
implies strict inequality in \eqref{eq:planar} for series-parallel
graphs when \(2k+1\ge5\) is prime.
For \(e(G)-v(G)\le4\), \eqref{eq:planar} follows from
\Cref{minimum-density}: either \(\rho(G)\le-4\), or
\(\rho(G)=-3\) and \(e(G)-v(G)=2\).

Suppose \(G\) minimizes \(e(G)-v(G)\) among counterexamples to
\Cref{planar-density}. Let \(G=H_1\cup H_2\) be a union of connected
edge-disjoint subgraphs meeting exactly at \(u,v\), neither a path.
There are no positive integers \(a,b\) with \(a+b=2k-1\) such that
every \(C_{2k+1}\)-coloring of \(H_1\) extends over a new \(u,v\)-path
of length \(a\) and every coloring of \(H_2\) extends over one of length \(b\).

Otherwise, form \(H_1^+,H_2^+\) by adding \(u,v\)-paths of lengths
\(b,a\), respectively, each drawn along a path in the opposite side.
A coloring of either graph would give two walks of lengths \(a,b\)
between the same colors, hence an odd closed walk of length \(2k-1\)
in \(C_{2k+1}\). Thus neither graph is colorable. In particular, no
new path duplicates an edge, since each \(H_i\) is colorable.

For \(e\in E(H_1)\), restrict a coloring of \(G-e\) to \(H_1-e\).
Its colors at \(u,v\) extend over the new path of length \(b\), since
they come from a coloring of \(H_2\). Deleting an edge of the new
path leaves two segments that extend from any coloring of \(H_1\).
The same argument applies to \(H_2^+\). Since neither \(H_i\) is a
path, neither augmented graph is a cycle. Both are therefore
\(C_{2k+1}\)-critical by \Cref{path-extension}.

Counting \(u,v\) twice, the augmented sides together have \(2k-1\)
more vertices and edges than \(G\). Thus \(e-v\) and
\(\rho+2=e-(2k+1)(e-v)-(2k-1)\) are additive. Since \(e-v\) is
positive on both sides, each satisfies \eqref{eq:planar} by minimality.
Adding their potential inequalities gives \eqref{eq:planar} for \(G\),
a contradiction.

\begin{question}\label{prime-density}
Let $k$ be an integer with $k\geq 2$. If \(2k+1\) is prime,
is the asymptotic minimum edge density of
\(C_{2k+1}\)-critical graphs strictly greater than \(\frac{2k+1}{2k}\)?
\end{question}

\section*{Declaration of AI usage}
In discussions with GPT-Pro 6.2 Astra and 6.3 Astra, the author drew on the preprints
of Jafari~\cite{Jafari} and Naserasr~\cite{Nas} to develop a
linear-algebraic potential method for bounding the edge density of
cycle-critical signed graphs. The author used Codex to explore proof
strategies, check arguments, and prepare the manuscript.
The author carefully reviewed, revised, and independently verified
all arguments developed with AI assistance. The author takes full
responsibility for the entire manuscript, including the mathematical
correctness of the results and the final formulation of the proofs.

\section*{Acknowledgments}
Zhouningxin Wang is supported by National Natural Science Foundation of China (No. 12301444) and the Fundamental Research Funds for the Central Universities, Nankai University.

\linespread{1}\selectfont

\end{document}